\documentclass[11pt]{amsart}

\usepackage[T1]{fontenc}
\usepackage{lmodern}
\usepackage{amsmath,amssymb,amsthm,mathtools}
\usepackage{microtype}
\AtBeginDocument{\begingroup\fontencoding{OT1}\footnotesize\endgroup}
\usepackage[letterpaper,margin=1in]{geometry}
\usepackage{xcolor}
\usepackage[colorlinks=true,linkcolor=blue!55!black,citecolor=blue!55!black,urlcolor=blue!55!black]{hyperref}

\newtheorem{theorem}{Theorem}[section]
\newtheorem{lemma}[theorem]{Lemma}
\newtheorem{prop}[theorem]{Proposition}
\newtheorem{corollary}[theorem]{Corollary}
\theoremstyle{definition}
\newtheorem{definition}[theorem]{Definition}
\newtheorem{remark}[theorem]{Remark}
\newtheorem{example}[theorem]{Example}
\theoremstyle{plain}
\newcommand{\repthmref}{}
\newtheorem*{repthminner}{Theorem~\repthmref}
\newenvironment{reptheorem}[1]{\renewcommand{\repthmref}{\ref{#1}}\begin{repthminner}}{\end{repthminner}}
\numberwithin{equation}{section}

\newcommand{\nn}{\mathbb{N}}
\newcommand{\zz}{\mathbb{Z}}
\newcommand{\qq}{\mathbb{Q}}
\newcommand{\rr}{\mathbb{R}}
\newcommand{\cc}{\mathbb{C}}
\newcommand{\F}{\mathbb{F}}
\newcommand{\A}{\mathcal{A}}
\DeclareMathOperator{\ord}{ord}
\DeclareMathOperator{\supp}{supp}
\DeclareMathOperator{\lcm}{lcm}
\DeclareMathOperator{\charac}{char}
\DeclareMathOperator{\Norm}{N}
\providecommand\ldb{[\![}
\providecommand\rdb{]\!]}

\title[On the atomicity of generalized Grams monoid algebras]{On the atomicity of generalized Grams monoid algebras}

\author{Felix Gotti}
\address{MIT Department of Mathematics, Cambridge, MA 02139}
\email{fgotti@mit.edu}

\author{Aarush Kulkarni}
\address{MIT PRIMES, Cambridge, MA 02139}
\email{aarushkulkarni26@gmail.com}

\author{Harold Polo}
\address{Clemson University, Clemson, SC 29634}
\email{haroldpolo@imath-lab.com}

\date{December 5, 2026}


\begin{document}

\begin{abstract}
    Let $M$ be the monoid generated by all unit fractions of the form $1/(d_n r_n)$ for positive integers $n$, where the positive integers $d_n$ form an unbounded sequence in which each term divides the next, and the integers $r_n$ are greater than one, pairwise coprime, and coprime to every term of that sequence. We prove that $M$ satisfies the almost ACCP but not the ACCP (the ascending chain condition on principal ideals), whereas its monoid algebra fails the quasi-ACCP over every field. Nevertheless, this algebra is atomic whenever the coefficient field is finitely generated over the rationals, over an algebraic extension of a finite field, or over an algebraically closed or real closed field. The proof also gives uniform bounds on factorization lengths for certain elements and shows that they satisfy the ACCP. For every such sequence of integers $d_n$ and every field, we construct an extension of that field of transcendence degree one over which the monoid algebra of every additive submonoid of the nonnegative rationals containing the reciprocal of every $d_n$ has a nonzero nonunit with no irreducible divisor. Consequently, in every characteristic, there is a tower of algebraic field extensions along which the monoid algebras of $M$ are atomic, not atomic, and atomic, respectively. In positive characteristic, when every $d_n$ is a power of the characteristic, the monoid algebra is not atomic over the perfect closure of the rational function field in one variable over the prime field.
\end{abstract}

\maketitle

\bigskip
\section{Introduction}
\label{sec:intro}

Throughout this paper, $\nn$ denotes the set of positive integers. Every algebraic structure we deal with in this paper is tacitly assumed to be commutative, and the monoids are assumed to be \emph{cancellative}, meaning that $a + b = a + c$ implies $b = c$ for all elements $a$, $b$, and $c$ of the monoid. Up to isomorphism, the rank-one torsion-free reduced monoids are the nontrivial additive submonoids of the monoid $\qq_{\ge 0}$ of nonnegative rational numbers (the terminology and a reference are given in Section~\ref{sec:prelim}). Accordingly, throughout this paper, every rank-one torsion-free reduced monoid is tacitly assumed to be an additive submonoid of $\qq_{\ge 0}$. An \emph{atom} of such a monoid is a nonzero element that cannot be written as a sum of two nonzero elements. The monoid is \emph{atomic} if every nonzero element is a finite sum of atoms. For a field $F$ and a rank-one torsion-free reduced monoid $M$, the \emph{monoid algebra} $F[M]$ consists of the finite formal sums $\sum_{s \in M} a_s x^s$ in a variable $x$, with coefficients $a_s \in F$ and exponents in $M$, where multiplication is determined by the rule $x^s x^{s'} = x^{s + s'}$ for all $s, s' \in M$. An integral domain is \emph{atomic} if every nonzero nonunit is a finite product of irreducibles. For a survey of atomicity and its behavior under ring constructions, including monoid algebras, see Coykendall and Gotti~\cite{CG25}.
\smallskip

A \emph{principal ideal} of an additive monoid $M$ is a subset of the form $s + M := \{s + t : t \in M\}$ for some $s \in M$. An element $s \in M$ \emph{satisfies the ascending chain condition on principal ideals} (ACCP) in $M$ if every ascending chain of principal ideals beginning at $s + M$ stabilizes. The monoid satisfies the ACCP if each of its elements does. It is well known that every nonzero element of $M$ that satisfies the ACCP is a finite sum of atoms. Therefore every monoid satisfying the ACCP is atomic, which implies that every integral domain satisfying the ACCP is atomic. The converse does not hold in general. The monoid $M$ satisfies the \emph{quasi-ACCP} if every finite nonempty subset $S \subseteq M$ has a common divisor $d \in M$ such that $s - d$ satisfies the ACCP for some $s \in S$. Here an element $d \in M$ \emph{divides} an element $s \in M$ if $s - d \in M$, in which case we write $d \mid_M s$. An atomic monoid satisfying the quasi-ACCP is said to satisfy the \emph{almost ACCP}. For an integral domain, these definitions apply to its multiplicative monoid of nonzero elements, with $s/d$ replacing $s - d$. The term almost ACCP comes from Bu, Gotti, Li, and Zhao~\cite{BGLZ26} and the term quasi-ACCP from Dani et al.~\cite{DGHLS25}; the almost ACCP is called the weak-ACCP by Gotti and Li~\cite{GL22a}.
\smallskip

The first atomic domain without the ACCP was constructed by Grams~\cite{aG74}, which corrected an assertion made by Cohn~\cite{pC68} according to which every atomic domain satisfies the ACCP. Grams' construction starts with the monoid algebra $F[M]$, where $F$ is a field and $M$ is the monoid generated by the fractions $1/(2^{n-1} p_n)$ for every $n \in \nn$, with $p_n$ denoting the $n$th odd prime; we call this monoid the \emph{classical Grams monoid}. The algebra $F[M]$ does not satisfy the ACCP. In order to obtain atomicity, Grams localized $F[M]$ at the multiplicative set consisting of the elements of $F[M]$ with nonzero constant coefficient, and she proved that the resulting localization is atomic. Atomicity is not preserved under localization in general, and Grams' argument gives no information on whether the monoid algebra $F[M]$ itself is atomic. The main purpose of this paper is to show that, provided that the field $F$ is chosen appropriately, the localization in Grams' construction is not needed: for many fields $F$, including $\qq$ and every finite field, the monoid algebra $F[M]$ of the classical Grams monoid is already atomic. We also show that the choice of the field matters, as there are fields $F$ for which $F[M]$ is not atomic.
\smallskip

Atomic domains without the ACCP are not easy to construct, and their construction has received a good deal of attention since Grams' example. Zaks~\cite{aZ82} gave two further constructions. Roitman~\cite{mR93} constructed an atomic domain whose polynomial extension is not atomic, which answered the ascent problem for atomicity in the negative; since the ACCP ascends to polynomial extensions, Roitman's domain does not satisfy the ACCP. More recently, Boynton and Coykendall~\cite{BC19} used pullbacks to construct an atomic domain without the ACCP. Gotti and Li~\cite{GL22b} proved that the polynomial extension of the domain constructed by Grams is also atomic, which yields another atomic domain without the ACCP, and they provided further constructions in their study of the almost ACCP~\cite{GL22a}. Finally, Bu, Gotti, Li, and Zhao~\cite{BGLZ26} constructed the first one-dimensional monoid algebras that are atomic but do not satisfy the ACCP: the atomic monoid algebras without the ACCP given earlier by Zaks~\cite{aZ82} and by Gotti and Li~\cite{GL23} are infinite-dimensional.
\smallskip

The almost ACCP provides a useful intermediate condition between atomicity and the ACCP. For instance, the one-dimensional monoid algebras constructed by Bu, Gotti, Li, and Zhao~\cite{BGLZ26} satisfy the almost ACCP but not the ACCP. Even the ACCP allows considerable variation in factorization lengths: Geroldinger and Gotti constructed monoid algebras satisfying the ACCP in which every nonempty subset of the set $\nn_{\ge 2}$ of integers greater than $1$ occurs as the set of lengths of factorizations into irreducibles of some element~\cite{GG25}.
\smallskip

Related work examines conditions weaker than atomicity and finiteness conditions on factorizations. Gonzalez, Gotti, and Panpaliya showed that neither almost atomicity nor quasi-atomicity ascends, in general, to monoid algebras over integral domains~\cite{GGP25}. Here an integral domain is \emph{almost atomic} if for each nonzero nonunit $r$ there are irreducibles $a_1, \ldots, a_k$ such that $a_1 \cdots a_k r$ is a product of irreducibles, and it is \emph{quasi-atomic} if for each nonzero nonunit $r$ there is a nonzero element $b$ such that $br$ is a product of irreducibles. These properties are distinct from the almost ACCP and the quasi-ACCP. Du and Gotti investigated finiteness conditions on factorizations and, in particular, the monoid algebra over $\qq$ of an antimatter monoid~\cite[Section~6.2]{DG25}; here \emph{antimatter} means that the monoid has no atoms. Du, Gotti, and Hong constructed an almost atomic monoid algebra in which every nonzero element has only finitely many nonassociate irreducible divisors, although the algebra is not atomic~\cite[Example~4.3]{DGH26}.
\smallskip

Divisibility conditions impose further restrictions on monoid algebras. Blitz, Gotti, Han, and Liang investigated the existence and finiteness of maximal common divisors and constructed atomic rank-one monoids with maximal common divisors whose algebras over finite fields are not atomic~\cite{BGHL26}. Here a \emph{maximal common divisor} of a nonempty finite subset $S$ of a monoid is a common divisor $d$ of $S$ such that the only common divisors of the set $\{s - d : s \in S\}$ are units. Cen, Gotti, Guo, and Ragnarsson characterized the \emph{D-property} for rank-one monoid algebras~\cite{CGGR26}. For nonzero elements $a$, $b$, and $c$ of a domain, this property requires that $a \mid bc$ and relative primality of $a$ and $b$ imply $a \mid c$; over a field, their characterization is equivalent to the exponent monoid being a \emph{valuation monoid}, meaning that every pair of its elements is comparable under divisibility.
\smallskip

Atomicity of the exponent monoid alone does not ensure atomicity of its algebra. Gotti and Rabinovitz constructed a rank-one atomic monoid whose monoid algebra over every integral domain is not atomic~\cite{GR25}. As mentioned above, the atomicity of the monoid algebras of the classical Grams monoid was not known. Liang, Wang, and Zhong ask whether there exists a field over which the monoid algebra of the classical Grams monoid is not atomic~\cite[Example~3.5]{LWZ24}. Related atomicity questions for other rank-one torsion-free reduced monoids are studied by Panpaliya~\cite{iP24}. We answer these questions for the classical Grams monoid and establish analogous results for the following larger class.

\begin{theorem} \label{thm:positive}
    Let $(d_n)_{n \ge 1}$ be an unbounded sequence of positive integers such that $d_n \mid d_{n+1}$ for every $n \in \nn$, and let $(r_n)_{n \ge 1}$ be a sequence of pairwise coprime integers greater than $1$ such that $\gcd(r_i, d_j) = 1$ for every $i, j \in \nn$. Let $M$ be the submonoid of $\qq_{\ge 0}$ generated by the set $\{1/(d_n r_n) : n \in \nn\}$; that is,
    \[
        M = \left\langle \frac{1}{d_n r_n} : n \in \nn \right\rangle.
    \]
    Then the following statements hold.
    \begin{enumerate}
        \item The monoid $M$ is atomic and satisfies the almost ACCP, but not the ACCP.
        \smallskip

        \item For every field $F$, the monoid algebra $F[M]$ fails the quasi-ACCP, and hence also fails the almost ACCP and the ACCP.
        \smallskip

        \item The monoid algebra $F[M]$ is atomic whenever $F$ is a finitely generated extension of a field $k$ that is $\qq$, algebraic over a finite field, algebraically closed, or real closed.
    \end{enumerate}
\end{theorem}

In particular, the atomicity conclusion holds for every number field, every field algebraic over a finite field, and every finitely generated extension of $\cc$ or $\rr$.
\smallskip

We call every monoid $M$ arising as in Theorem~\ref{thm:positive} from sequences $(d_n)_{n \ge 1}$ and $(r_n)_{n \ge 1}$ a \emph{generalized Grams monoid}. Choosing $d_n = 2^{n-1}$ and $r_n$ to be the $n$th odd prime for every $n \in \nn$ gives the classical Grams monoid, in the normalization of Liang, Wang, and Zhong~\cite[Example~3.5]{LWZ24}. For a prime $p$, taking $d_n = p^n$ for every $n \in \nn$ and pairwise distinct primes $r_n \ne p$ gives the familiar prime-power variants. Further notation is fixed in Section~\ref{sec:prelim}.
\smallskip

The next two theorems show that the coefficient-field hypothesis in the atomicity statement cannot be omitted. Their conclusions apply to every rank-one torsion-free reduced monoid containing the elements indicated in each statement.

\begin{theorem} \label{thm:perfect}
    Let $p$ be a prime, let $t$ be transcendental over $\F_p$, let $F$ be the perfect closure of $\F_p(t)$, and let $M_0$ be a rank-one torsion-free reduced monoid containing $\zz[1/p]_{\ge 0}$. Then $x + t$ has no irreducible divisor in $F[M_0]$. In particular, $F[M_0]$ is not atomic.
\end{theorem}

\begin{theorem} \label{thm:tower}
    Let $(d_n)_{n \ge 1}$ be an unbounded sequence of positive integers such that $d_n \mid d_{n+1}$ for every $n \in \nn$, and let $k$ be a field. There exist an extension $F/k$ of transcendence degree one and an element $t \in F$ transcendental over $k$ such that, for every rank-one torsion-free reduced monoid $M_0$ containing $1/d_n$ for every $n \in \nn$, the element $x - t$ has no irreducible divisor in $F[M_0]$. Consequently, for every such monoid $M_0$, the monoid algebra $F[M_0]$ is not atomic.
\end{theorem}

The field $F$ in Theorem~\ref{thm:tower} can be chosen algebraic over $k(t)$, where $k$ and $t$ are as in that theorem. Taking $k$ to be a prime field therefore gives an algebraic tower $k(t) \subseteq F \subseteq \overline F$, where $\overline F$ is an algebraic closure of $F$, such that, for every generalized Grams monoid $M$ built from the same sequence $(d_n)_{n \ge 1}$, the algebras $k(t)[M]$ and $\overline F[M]$ are atomic, whereas $F[M]$ is not atomic; see Corollary~\ref{cor:nonmonotone}. Thus, atomicity can fail and then hold again along algebraic coefficient-field extensions. On the positive side, the degree estimates in Lemma~\ref{lem:substitution} give uniform bounds on the lengths of factorizations of certain elements and show that those elements satisfy the ACCP.
\smallskip

Section~\ref{sec:prelim} fixes the notation and collects well-known facts on factorizations in monoid algebras. Section~\ref{sec:technical} gives a criterion for a monoid algebra to fail the quasi-ACCP and establishes the degree bounds for radical extensions and the denominator bounds used in the later sections. Section~\ref{sec:grams} establishes a canonical expression for the elements of a generalized Grams monoid $M$, reduces atomicity to a subalgebra with nested cyclic exponent monoids, and proves Theorem~\ref{thm:positive}; it ends with an alternative argument over finite prime fields. Section~\ref{sec:towers} constructs the coefficient fields in Theorems~\ref{thm:perfect} and~\ref{thm:tower}, proves these two theorems, and deduces Corollary~\ref{cor:nonmonotone}.

\bigskip
\section{Preliminaries}
\label{sec:prelim}

Recall that $\nn$ denotes the set of positive integers. We let $\nn_0$ denote the set of nonnegative integers, and for a prime $p$, we let $\F_p$ denote the field with $p$ elements. For $S \subseteq \rr$ and $q \in \rr$, we set $S_{\ge q} := \{s \in S : s \ge q\}$ and $S_{> q} := \{s \in S : s > q\}$. For subsets $S$ and $T$ of $\qq$, we set
\[
    S + T := \{s + t : s \in S \text{ and } t \in T\} \quad \text{and} \quad S - T := \{s - t : s \in S \text{ and } t \in T\}.
\]
In addition, for $q \in \qq$ and $S \subseteq \qq$, we set $q + S := \{q + s : s \in S\}$ and $qS := \{qs : s \in S\}$. The \emph{reduced denominator} of $q \in \qq$ is the unique $d \in \nn$ such that $q = n/d$ for some $n \in \zz$ with $\gcd(n, d) = 1$.
\smallskip

All monoids are commutative and cancellative, and we write them additively unless we say otherwise. Let $M$ be a monoid. An element $u \in M$ is a \emph{unit} if $u + u' = 0$ for some $u' \in M$, and $M$ is \emph{reduced} if $0$ is its only unit. The \emph{quotient group} of $M$ is the abelian group of formal differences of elements of $M$. The monoid $M$ is \emph{torsion-free} if its quotient group is torsion-free, and the \emph{rank} of $M$ is the rank of its quotient group, that is, the dimension of the $\qq$-vector space obtained from the quotient group by tensoring with $\qq$. Geroldinger, Gotti, and Tringali~\cite[Theorem~3.12(1)]{GGT21} proved that every rank-one torsion-free reduced monoid is isomorphic to an additive submonoid of $\qq_{\ge 0}$. Conversely, every nontrivial additive submonoid of $\qq_{\ge 0}$ is a rank-one torsion-free reduced monoid. As stated in the introduction, every rank-one torsion-free reduced monoid in this paper is therefore assumed to be an additive submonoid of $\qq_{\ge 0}$.
\smallskip

For $a, b \in \zz$ with $a \le b$, we set $\ldb a, b \rdb := \{a, a + 1, \ldots, b\}$. For an additive monoid $M$ and a subset $S$ of $M$, we let $\langle S \rangle$ denote the submonoid of $M$ generated by $S$, and we let $\A(M)$ denote the set of atoms of $M$.
\smallskip

For a field $F$ and a rank-one torsion-free reduced monoid $M$, the monoid algebra $F[M]$ consists of finite sums $f = \sum_{s \in M} a_s x^s$, where $a_s \in F$ for all $s \in M$. For such a sum $f$ with $f \ne 0$, we call
\[
    \supp f := \{s \in M : a_s \ne 0\}
\]
the \emph{support} of $f$, and we call $\deg f := \max \supp f$ and $\ord f := \min \supp f$ the \emph{degree} and the \emph{order} of $f$, respectively. If $f$ and $g$ are nonzero elements of $F[M]$ then the coefficients of $x^{\deg f + \deg g}$ and $x^{\ord f + \ord g}$ in $fg$ are nonzero. Hence $F[M]$ is an integral domain, and
\[
    \deg(fg) = \deg f + \deg g \quad \text{and} \quad \ord(fg) = \ord f + \ord g
\]
for all nonzero $f, g \in F[M]$. For an integral domain $R$, we let $R^\times$ denote the group of units of $R$. Since the degree is additive, every unit of $F[M]$ has degree $0$, and so $F[M]^\times = F^\times$, where we identify $F$ with the subfield $\{cx^0 : c \in F\}$ of $F[M]$. We call an element of $F[M]$ \emph{constant} if it belongs to $F$ and \emph{nonconstant} otherwise; thus, the nonconstant elements of $F[M]$ are precisely its nonzero nonunits. A \emph{monomial} will always mean an element of the form $cx^s$, where $c \in F^\times$ and $s \in M$. If $N$ is a submonoid of $M$ then we regard $F[N]$ as the subring of $F[M]$ consisting of the elements whose exponents all belong to $N$; in particular, every monoid algebra in this paper is a subring of $F[\qq_{\ge 0}]$. We identify the polynomial ring $F[y]$ with the monoid algebra $F[\nn_0]$ in the variable $y$, so that the support, the degree, and the order are also defined for nonzero polynomials. For $h = \sum_{i = 0}^k c_i y^i \in F[y]$ with $c_0, \ldots, c_k \in F$, and for $b \in \qq_{\ge 0}$, we set $h(x^b) := \sum_{i = 0}^k c_i x^{ib}$ and say that $h(x^b)$ is obtained from $h$ by \emph{substituting} $y = x^b$; if $b \in M$ then $h(x^b) \in F[M]$.
\smallskip

Let $F$ be a field, and let $M$ be a rank-one torsion-free reduced monoid. For $n \in \nn$, we let $\phi_n \colon F[(1/n)\nn_0] \to F[y]$ denote the $F$-algebra isomorphism determined by the assignment $x^{1/n} \mapsto y$, where $F[(1/n)\nn_0]$ is viewed inside $F[\qq_{\ge 0}]$, and so the inclusion $(1/n)\nn_0 \subseteq M$ is not required. For every $n \in \nn$ and all nonzero $f \in F[(1/n)\nn_0]$, the equalities $\supp \phi_n(f) = n \supp f$ and $\deg \phi_n(f) = n \deg f$ hold. In addition, for each finite subset $S$ of $F[M]$ and every $n_0 \in \nn$, there is a multiple $n \in \nn$ of $n_0$ such that $S \subseteq F[(1/n)\nn_0]$, and every multiple of $n$ has the same property.
\smallskip

Let $D$ be an integral domain, and let $f \in D$ be a nonzero nonunit. A \emph{factorization} of $f$ into nonunits (resp., into irreducibles) is an expression $f = f_1 \cdots f_k$, where $f_1, \ldots, f_k$ are nonunits (resp., irreducibles) of $D$; the number $k$ of factors is the \emph{length} of the factorization. We say that $f$ \emph{is a product of irreducibles} if it has a factorization into irreducibles.
\smallskip

For a field $F$ and a rank-one torsion-free reduced monoid $M$, the following three facts are well known and routine to prove, and we will use them throughout the paper without explicit mention.
\begin{itemize}
    \item If $fg = x^d$ for some $d \in M$ and nonzero $f, g \in F[M]$ then $f$ and $g$ are monomials.
    \smallskip

    \item For $d \in M$, the monomial $x^d$ is irreducible in $F[M]$ if and only if $d \in \A(M)$.
    \smallskip

    \item If $d \in M$ is a finite sum of atoms of $M$ then $x^d$ is a product of irreducibles, with the empty sum and product allowed. Consequently, if $M$ is atomic then every monomial of $F[M]$ is a unit or a product of irreducibles.
\end{itemize}
\smallskip

For general background on factorization theory, including the notions of this area that we do not recall here, we refer the reader to the monograph~\cite{GH06} by Geroldinger and Halter-Koch. For general background on monoid algebras, we refer the reader to the book~\cite{rG84} by Gilmer. For a recent account of atomicity in integral domains, we refer the reader to the survey~\cite{CG25} by Coykendall and Gotti.
\smallskip

For a prime $\ell$, we let $v_\ell$ denote the usual $\ell$-adic valuation on $\qq^\times$, normalized by $v_\ell(\ell) = 1$, and we set $v_\ell(0) := +\infty$.
\smallskip

We record the following basic property of $\ell$-adic valuations for later use.

\begin{remark} \label{rem:valuation}
    For a prime $\ell$ and $c_1, \ldots, c_n \in \qq$, the following inequality holds:
    \[
        v_\ell(c_1 + \cdots + c_n) \ge \min_{1 \le i \le n} v_\ell(c_i).
    \]
    Equality holds if exactly one summand has the minimum valuation.
\end{remark}

According to Gotti~\cite[Proposition~4.5]{fG19}, every submonoid $P$ of $\rr_{\ge 0}$ such that $0$ is not a limit point of $P \setminus \{0\}$ is a \emph{BF-monoid}, which means that, for each $s \in P$, the number of summands in the expressions of $s$ as a sum of nonzero elements of $P$ is bounded. According to Gotti~\cite[Proposition~4.4(1)]{fG22}, the monoid algebra of a rank-one torsion-free reduced BF-monoid over a field is a \emph{BF-domain}, which means that, for each nonzero nonunit of the algebra, the lengths of its factorizations into nonunits are bounded. The same reasoning applies, for a field $F$ and a rank-one torsion-free reduced monoid $M$, to a nonconstant element $f \in F[M]$ whose nonconstant divisors have degree at least $\varepsilon$ for some $\varepsilon \in \qq_{> 0}$: since the degree is additive, a factorization of $f$ into $k$ nonunits satisfies $k \varepsilon \le \deg f$, so the lengths of the factorizations of $f$ into nonunits are bounded, and each factorization of maximal length consists of irreducibles. Using these observations, we obtain the following well-known lemma.

\begin{lemma} \label{lem:degree}
    Let $F$ be a field, let $M$ be a rank-one torsion-free reduced monoid, let $f \in F[M]$ be nonconstant, and let $\varepsilon \in \qq_{> 0}$. If every nonconstant divisor of $f$ in $F[M]$ has degree at least $\varepsilon$ then $f$ is a product of irreducibles.
\end{lemma}

We will use the following lemma to show that certain monoids and monoid algebras do not satisfy the ACCP.

\begin{lemma} \label{lem:descending}
    Let $F$ be a field, and let $M$ be a rank-one torsion-free reduced monoid containing pairwise distinct elements $b_1, b_2, \ldots$ such that $b_n - b_{n+1} \in M$ for every $n \in \nn$. Then neither $M$ nor $F[M]$ satisfies the ACCP.
\end{lemma}

\begin{proof}
    For every $n \in \nn$, the difference $b_n - b_{n+1}$ is positive. Consequently, both
    \[
        b_1 + M \subsetneq b_2 + M \subsetneq \cdots \quad \text{and} \quad x^{b_1} F[M] \subsetneq x^{b_2} F[M] \subsetneq \cdots
    \]
    are strictly ascending chains of principal ideals of $M$ and $F[M]$, respectively.
\end{proof}

\bigskip
\section{Technical Preparation}
\label{sec:technical}

In this section, we collect the technical results used in the proofs of the main theorems: a criterion for a monoid algebra to fail the quasi-ACCP, lower bounds for the degrees of radical extensions together with their consequences for factorizations in monoid algebras, and denominator bounds for monoids, which we use to treat the polynomials having a root of unity as a root.
\smallskip

The following proposition provides a simple condition under which a monoid algebra fails the quasi-ACCP.

\begin{prop} \label{prop:no-quasi}
    Let $F$ be a field, and let $M$ be a rank-one torsion-free reduced monoid containing a strictly decreasing sequence $(b_n)_{n \ge 0}$ of positive elements such that $b_n/b_{n+1} \in \nn_{\ge 2}$ for every $n \in \nn_0$. Then $F[M]$ fails the quasi-ACCP, and hence also fails the almost ACCP and the ACCP.
\end{prop}

\begin{proof}
    For every $n \in \nn_0$, set $q_n := b_n/b_{n+1}$, which belongs to $\nn_{\ge 2}$. The identities
    \[
        x^{b_n} = x^{b_{n+1}} x^{(q_n - 1) b_{n+1}} \quad \text{and} \quad 1 - x^{b_n} = (1 - x^{b_{n+1}}) \sum_{j = 0}^{q_n - 1} x^{j b_{n+1}}
    \]
    hold in $F[M]$ for every $n \in \nn_0$, and in each of them the second factor on the right-hand side is nonconstant. These identities give strictly ascending chains of principal ideals beginning at $x^{b_0} F[M]$ and $(1 - x^{b_0}) F[M]$, respectively. Therefore neither $x^{b_0}$ nor $1 - x^{b_0}$ satisfies the ACCP. Every common divisor of these two elements divides their sum, which is $1$, and so every such common divisor is a unit. Thus, dividing these two elements by a common divisor leaves associates of them, and whether an element satisfies the ACCP is invariant under association. Hence the set $\{x^{b_0}, 1 - x^{b_0}\}$ violates the quasi-ACCP.
\end{proof}

The next two lemmas concern the roots of irreducible polynomials: the first one deals with roots of unity, while the second one gives lower bounds for the degrees of certain radical extensions.

\begin{lemma} \label{lem:root-orders}
    Let $F$ be a field, and let $h \in F[y]$ be irreducible. If one root of $h$ in an algebraic closure of $F$ is a root of unity then all roots of $h$ have the same finite multiplicative order.
\end{lemma}

\begin{proof}
    For every pair of roots $\alpha$ and $\beta$ of $h$, the isomorphisms $F[y]/(h) \cong F(\alpha)$ and $F[y]/(h) \cong F(\beta)$ induce an $F$-isomorphism carrying $\alpha$ to $\beta$. Such an isomorphism preserves multiplicative order. Hence if one root of $h$ is a root of unity then all the roots of $h$ are roots of unity of the same order.
\end{proof}

\begin{lemma} \label{lem:radical-degree}
    Let $E$ be a field, fix an algebraic closure of $E$, and let $\alpha \in E^\times$.
    \begin{enumerate}
        \item If $E$ is finitely generated over a subfield $k$ and $\alpha$ is transcendental over $k$ then there exists $c \in \nn$ such that
        \[
            [E(\beta) : E] \ge \frac{n}{c}
        \]
        for every $n \in \nn$ and every element $\beta$ of the fixed algebraic closure of $E$ satisfying $\beta^n = \alpha$.
        \smallskip

        \item The same conclusion holds if $E$ is finitely generated over $\qq$ and $\alpha$ is not a root of unity.
    \end{enumerate}
\end{lemma}

\begin{proof}
    (1) Suppose that $E$ is finitely generated over a subfield $k$ and that $\alpha$ is transcendental over $k$. Extend $\alpha$ to a transcendence basis $\alpha, t_2, \ldots, t_r$ of $E/k$, and set $L := k(\alpha, t_2, \ldots, t_r)$. Then $c := [E : L]$ is finite. Eisenstein's criterion at the prime $\alpha$ of the polynomial ring $k(t_2, \ldots, t_r)[\alpha]$ shows that $y^n - \alpha$ is irreducible over $L$ for every $n \in \nn$. This argument also applies when $n$ is divisible by the characteristic of $k$. Now let $n \in \nn$, and let $\beta$ be an element of the fixed algebraic closure of $E$ satisfying $\beta^n = \alpha$. Then
    \[
        n = [L(\beta) : L] \le [E(\beta) : L] = [E(\beta) : E] c.
    \]
    \smallskip

    (2) Suppose that $E$ is finitely generated over $\qq$ and that $\alpha$ is not a root of unity. Part~(1) handles the case in which $\alpha$ is transcendental over $\qq$. Suppose that $\alpha$ is algebraic over $\qq$, and let $K$ be the relative algebraic closure of $\qq$ in $E$. We first verify that $K$ is a number field. Choose a transcendence basis $t_1, \ldots, t_r$ of $E/\qq$ and set $d := [E : \qq(t_1, \ldots, t_r)]$. For every finite extension $K_0/\qq$ contained in $K$, we obtain
    \[
        [K_0 : \qq] = [K_0(t_1, \ldots, t_r) : \qq(t_1, \ldots, t_r)] \le d.
    \]
    Choose such a field $K_0$ of maximal degree. For each $z \in K$, the field $K_0(z)$ is another finite extension of $\qq$ contained in $K$, so maximality gives $K_0(z) = K_0$. Thus, $K = K_0$ is a number field.

    Let $n \in \nn$, and let $\beta$ be an element of the fixed algebraic closure of $E$ satisfying $\beta^n = \alpha$. Then $\beta$ is algebraic over $K$. Set $L := K(\beta)$, and let $q$ be the monic minimal polynomial of $\beta$ over $E$. Since $q$ divides the minimal polynomial of $\beta$ over $K$, all its roots are algebraic over $K$. Its coefficients are therefore algebraic over $\qq$ and belong to $E$, so they lie in $K$. Consequently,
    \[
        [E(\beta) : E] = [K(\beta) : K] = [L : K].
    \]
    It remains to bound $[L : K]$ from below. Let $\mathcal{O}_K$ and $\mathcal{O}_L$ denote the rings of integers of $K$ and $L$, respectively. We split the rest of the argument into two cases, according to whether $\alpha \in \mathcal{O}_K^\times$.

    Suppose first that $\alpha \notin \mathcal{O}_K^\times$. Choose a nonzero prime ideal $\mathfrak{p}$ of $\mathcal{O}_K$ with $v_{\mathfrak{p}}(\alpha) \ne 0$, where $v_{\mathfrak{p}}$ denotes the $\mathfrak{p}$-adic valuation on $K$, normalized to have value group $\zz$. Choose a prime ideal $\mathfrak{P}$ of $\mathcal{O}_L$ above $\mathfrak{p}$, and let $e := e(\mathfrak{P}/\mathfrak{p})$ denote the corresponding ramification index. Let $v_{\mathfrak{P}}$ denote the $\mathfrak{P}$-adic valuation on $L$, normalized to have value group $\zz$. Taking valuations in $\beta^n = \alpha$ gives
    \[
        n v_{\mathfrak{P}}(\beta) = e v_{\mathfrak{p}}(\alpha).
    \]
    Hence $n/\gcd(n, |v_{\mathfrak{p}}(\alpha)|) \mid e$, and
    \[
        [L : K] \ge e \ge \frac{n}{\gcd(n, |v_{\mathfrak{p}}(\alpha)|)} \ge \frac{n}{|v_{\mathfrak{p}}(\alpha)|}.
    \]

    Suppose instead that $\alpha \in \mathcal{O}_K^\times$. Dirichlet's unit theorem~\cite[Theorem~5.1]{jM20} gives a homomorphism $\lambda \colon \mathcal{O}_K^\times \to \zz$ with $\lambda(\alpha) \ne 0$, since $\alpha$ is not a root of unity. Since $\beta^n = \alpha$, both $\beta$ and $\beta^{-1}$ are algebraic integers. Thus, $\beta \in \mathcal{O}_L^\times$ and $\Norm_{L/K}(\beta) \in \mathcal{O}_K^\times$. Taking norms and then applying $\lambda$ gives
    \[
        \Norm_{L/K}(\beta)^n = \alpha^{[L : K]} \quad \text{and} \quad n \lambda\bigl(\Norm_{L/K}(\beta)\bigr) = [L : K] \lambda(\alpha).
    \]
    Therefore $n/\gcd(n, |\lambda(\alpha)|) \mid [L : K]$, and so $[L : K] \ge n/|\lambda(\alpha)|$. In both cases, the denominator of the lower bound is a positive integer that depends only on $K$ and $\alpha$, and not on $n$ or $\beta$, so it can be taken as $c$.
\end{proof}

The following corollary turns such bounds for radical extensions into lower bounds for the degrees of the irreducible factors of $h(y^n)$, where $h$ is an irreducible polynomial over a field and $n \in \nn$.

\begin{corollary} \label{cor:composition-degree}
    Let $F$ be a field, and let $h \in F[y]$ be a nonconstant irreducible polynomial with $h(0) \ne 0$. Suppose that there exists $c \in \nn$ such that
    \[
        [F(\alpha, \beta) : F(\alpha)] \ge \frac{n}{c}
    \]
    for every root $\alpha$ of $h$ in a fixed algebraic closure of $F$, every $n \in \nn$, and every element $\beta$ of that algebraic closure satisfying $\beta^n = \alpha$. Then, for every $n \in \nn$, every irreducible factor of $h(y^n)$ has degree at least $(n \deg h)/c$. In particular, for every $n \in \nn$, a factorization of $h(y^n)$ into irreducibles has at most $c$ factors, counted with multiplicity.
\end{corollary}

\begin{proof}
    Let $n \in \nn$, let $q$ be an irreducible factor of $h(y^n)$, and let $\beta$ be a root of $q$. Then $\alpha := \beta^n$ is a root of $h$ and $F(\alpha, \beta) = F(\beta)$. Hence
    \[
        \deg q = [F(\beta) : F] = [F(\beta) : F(\alpha)] [F(\alpha) : F] \ge \frac{n \deg h}{c}.
    \]
    The last assertion follows by adding the degrees of the irreducible factors, with multiplicity.
\end{proof}

We now transfer these degree bounds from polynomial rings to monoid algebras.

\begin{lemma} \label{lem:substitution}
    Let $F$ be a field, let $M$ be a rank-one torsion-free reduced monoid, and let $b \in M \setminus \{0\}$. Suppose that $h \in F[y]$ is nonconstant and that, for some $c \in \nn$, every irreducible factor of $h(y^n)$ has degree at least $(n \deg h)/c$ for every $n \in \nn$. Then every factorization of $h(x^b)$ into nonunits of $F[M]$ has length at most $c$. In particular, $h(x^b)$ satisfies the ACCP and is a product of irreducibles in $F[M]$.
\end{lemma}

\begin{proof}
    Suppose that $h(x^b) = gg'$ for some $g, g' \in F[M]$ with $g$ nonconstant. Choose $d \in \nn$ such that $g, g' \in F[(1/d)\nn_0]$ and $db \in \nn$. The polynomial $\phi_d(g)$ is a nonconstant divisor of $h(y^{db})$, so
    \[
        d \deg g = \deg \phi_d(g) \ge \frac{db \deg h}{c}.
    \]
    Thus, every nonconstant divisor of $h(x^b)$ has degree at least $(b \deg h)/c$. Now suppose that $h(x^b) = f_1 \cdots f_k$, where $f_1, \ldots, f_k$ are nonunits of $F[M]$. Then
    \[
        k \frac{b \deg h}{c} \le \sum_{i = 1}^k \deg f_i = b \deg h,
    \]
    so $k \le c$. For every $r \in \nn$, an ascending chain of principal ideals beginning at $h(x^b)F[M]$ with $r$ strict inclusions yields a factorization of $h(x^b)$ into at least $r$ nonunits. Hence every such ascending chain of principal ideals has at most $c$ strict inclusions, which proves that $h(x^b)$ satisfies the ACCP, and so $h(x^b)$ is a product of irreducibles in $F[M]$.
\end{proof}

Combining the previous results, we obtain the following corollary, which handles the irreducible polynomials none of whose roots is a root of unity.

\begin{corollary} \label{cor:non-torsion}
    Let $F$ be a field, let $M$ be a rank-one torsion-free reduced monoid, let $b \in M \setminus \{0\}$, and let $h \in F[y]$ be a nonconstant irreducible polynomial with $h(0) \ne 0$. If either of the following conditions holds then $h(x^b)$ satisfies the ACCP and is a product of irreducibles in $F[M]$.
    \begin{enumerate}
        \item The field $F$ is finitely generated over $\qq$, and no root of $h$ is a root of unity.
        \smallskip

        \item The field $F$ is finitely generated over a subfield $k$, and every root of $h$ is transcendental over $k$.
    \end{enumerate}
    Moreover, there is a bound on the lengths of all factorizations of $h(x^b)$ into nonunits that depends only on $F$ and $h$, independently of $b$ and $M$.
\end{corollary}

\begin{proof}
    For every root $\alpha$ of $h$, set $E_\alpha := F(\alpha)$, which is a finite extension of $F$. We first show that, under either condition, there exists $c \in \nn$ satisfying the hypothesis of Corollary~\ref{cor:composition-degree}.

    (1) Suppose that $F$ is finitely generated over $\qq$ and that no root of $h$ is a root of unity. For every root $\alpha$ of $h$, the field $E_\alpha$ is finitely generated over $\qq$, so Lemma~\ref{lem:radical-degree}(2) yields a constant $c_\alpha \in \nn$ for the pair $(E_\alpha, \alpha)$. Let $c$ be the maximum of the constants $c_\alpha$ over the finitely many distinct roots of $h$.
    \smallskip

    (2) Suppose that $F$ is finitely generated over a subfield $k$ and that every root of $h$ is transcendental over $k$. For every root $\alpha$ of $h$, the field $E_\alpha$ is finitely generated over $k$, so Lemma~\ref{lem:radical-degree}(1) yields a constant $c_\alpha \in \nn$ for the pair $(E_\alpha, \alpha)$. Again, let $c$ be the maximum of the constants $c_\alpha$.

    In both cases, Corollary~\ref{cor:composition-degree} shows that, for every $n \in \nn$, every irreducible factor of $h(y^n)$ has degree at least $(n \deg h)/c$. The constant $c$ depends only on $F$ and $h$, so Lemma~\ref{lem:substitution} proves all the assertions.
\end{proof}

The following example illustrates Corollary~\ref{cor:non-torsion} and shows that its hypotheses on the field cannot be dropped.

\begin{example} \label{ex:x-minus-two}
    Let $M$ be a rank-one torsion-free reduced monoid, and let $b \in M \setminus \{0\}$. Set $h := y - 2 \in \qq[y]$. For every $n \in \nn$, the polynomial $h(y^n) = y^n - 2$ is irreducible in $\qq[y]$ by Eisenstein's criterion at the prime $2$. Hence the hypothesis of Lemma~\ref{lem:substitution} holds with $c = 1$, and so every factorization of $x^b - 2$ into nonunits of $\qq[M]$ has length $1$. Thus, $x^b - 2$ is irreducible in $\qq[M]$.

    The situation changes when we replace $\qq$ by $\rr$. Suppose that $1/2^n \in M$ for every $n \in \nn$, which happens, for instance, when $M$ is the classical Grams monoid. For every $n \in \nn_0$, let $\theta_n$ denote the positive real number satisfying $\theta_n^{2^n} = 2$. Then, for every $n \in \nn_0$, the equality
    \[
        x^{1/2^n} - \theta_n = \bigl(x^{1/2^{n+1}} - \theta_{n+1}\bigr) \bigl(x^{1/2^{n+1}} + \theta_{n+1}\bigr)
    \]
    holds in $\rr[M]$, and both factors on its right-hand side are nonunits. Therefore the principal ideals generated by the elements $x^{1/2^n} - \theta_n$ for $n \in \nn_0$ form a strictly ascending chain beginning at $(x - 2)\rr[M]$. Thus, the element $x - 2$, which is irreducible in $\qq[M]$, does not satisfy the ACCP in $\rr[M]$. This does not contradict Corollary~\ref{cor:non-torsion}: the field $\rr$ is not finitely generated over $\qq$, and the root $2$ of $h$ is algebraic over every subfield of $\rr$. \hfill $\blacksquare$
\end{example}

Corollary~\ref{cor:non-torsion} applies when the roots are not roots of unity and the field satisfies the stated hypotheses. For the remaining case, we use bounds on the occurrence of a prime in the denominators of elements of a rank-one torsion-free reduced monoid, which we introduce in the following definition.

\begin{definition} \label{def:denominator-bounds}
    Let $M$ be a rank-one torsion-free reduced monoid, let $\ell$ be a prime, let $\kappa \in \nn_0$, and let $\varepsilon \in \qq_{> 0}$. We say that $\ell$ satisfies the \emph{$(\kappa, \varepsilon)$-denominator bounds on $M$} if $v_\ell(s) \ge -\kappa$ for all $s \in M$ and, in addition, $s \ge \varepsilon$ for all $s \in M$ with $v_\ell(s) < 0$.
\end{definition}

The following lemma provides a convenient source of denominator bounds.

\begin{lemma} \label{lem:finite-denominators}
    Let $A \subseteq \qq_{> 0}$ generate a rank-one torsion-free reduced monoid $M$, and let $\ell$ be a prime. Suppose that $S := \{a \in A : v_\ell(a) < 0\}$ is finite. If $S$ is empty then $v_\ell(s) \ge 0$ for all $s \in M$. If $S$ is nonempty then $\ell$ satisfies the $(\kappa, \varepsilon)$-denominator bounds on $M$, where
    \[
        \kappa := \max_{a \in S} \{-v_\ell(a)\} \quad \text{and} \quad \varepsilon := \min S.
    \]
\end{lemma}

\begin{proof}
    Every element of $M$ is a finite sum of nonnegative integer multiples of elements of $A$. If $S$ is empty then each nonzero summand has valuation at least $0$, and Remark~\ref{rem:valuation} gives the corresponding bound for the sum. Suppose now that $S$ is nonempty, and let $\kappa$ and $\varepsilon$ be as in the statement. Each nonzero summand has valuation at least $-\kappa$, and Remark~\ref{rem:valuation} gives the corresponding bound for the sum. If the sum has negative valuation, at least one nonzero summand involves an element $a \in S$. Since all summands are nonnegative, the sum is at least $a$, and $a \ge \varepsilon$.
\end{proof}

Denominator bounds restrict the supports of the elements of small degree, as the following corollary indicates.

\begin{corollary} \label{cor:small-support}
    Let $F$ be a field, let $M$ be a rank-one torsion-free reduced monoid, let $\kappa \in \nn_0$ and $\varepsilon \in \qq_{> 0}$, and suppose that a prime $\ell$ satisfies the $(\kappa, \varepsilon)$-denominator bounds on $M$. If $g \in F[M] \setminus \{0\}$ satisfies $\deg g < \varepsilon$ then $v_\ell(s) \ge 0$ for every $s \in \supp g$.
\end{corollary}

\begin{proof}
    Let $g \in F[M] \setminus \{0\}$ satisfy $\deg g < \varepsilon$. Every $s \in \supp g$ is an element of $M$ satisfying $s \le \deg g < \varepsilon$, and so the denominator bounds give $v_\ell(s) \ge 0$.
\end{proof}

The next lemma is the key step in our treatment of the irreducible polynomials whose roots are roots of unity.

\begin{lemma} \label{lem:torsion-local}
    Let $F$ be a field, and let $M$ be a rank-one torsion-free reduced monoid. Let $\kappa \in \nn$ and $\varepsilon \in \qq_{> 0}$, and suppose that a prime $\ell \ne \charac F$ satisfies the $(\kappa, \varepsilon)$-denominator bounds on $M$. Let $a \in M$ satisfy $v_\ell(a) = -\kappa$. If $h \in F[y]$ is a nonconstant irreducible polynomial whose roots are roots of unity of order $m \in \nn$ with $v_\ell(m) \le \kappa$ then $h(x^a)$ is a product of irreducibles in $F[M]$.
\end{lemma}

\begin{proof}
    Let $h \in F[y]$ be a nonconstant irreducible polynomial whose roots are roots of unity of order $m \in \nn$ with $v_\ell(m) \le \kappa$, and let $h(x^a) = gg'$ for some $g, g' \in F[M]$ with $g$ nonconstant. Let $d \in \nn$ be the least common multiple of the reduced denominators of $a$ and all exponents in $\supp g \cup \supp g'$. The denominator bounds and the equality $v_\ell(a) = -\kappa$ give $v_\ell(d) = \kappa$, so $da \in \nn$ and $\ell \nmid da$. Set $g_0 := \phi_d(g)$. Then $g_0$ is a nonconstant divisor of $h(y^{da})$.

    Every root $\alpha$ of $h(y^{da})$ is a root of unity. If $k \in \nn$ is its order then $k/\gcd(k, da) = m$, and hence
    \[
        v_\ell(k) = v_\ell(m) \le \kappa.
    \]
    We claim that $g_0 \notin F[y^{\ell^\kappa}]$. Suppose otherwise. Since $\ell \ne \charac F$, an algebraic closure of $F$ contains all $\ell^\kappa$ distinct $\ell^\kappa$th roots of unity. For every root $\alpha$ of $g_0$ and every such root of unity $\eta$, the element $\eta\alpha$ is also a root of $g_0$.

    Fix a root $\alpha$ of $g_0$, set $t := v_\ell(m)$, and write $\alpha = \alpha_1\alpha_2$, where the root of unity $\alpha_1$ has order $\ell^t$ and the root of unity $\alpha_2$ has order coprime to $\ell$. If $t < \kappa$, choose an $\ell^\kappa$th root of unity $\eta$ of order $\ell^{t+1}$. Then the order of $\eta\alpha$ has $\ell$-adic valuation $t + 1$. If $t = \kappa$, choose $\eta := \alpha_1^{-1}$. Then $\eta\alpha = \alpha_2$ has order coprime to $\ell$, whereas $\kappa \ge 1$. Both cases contradict the fact that the order of every root of $h(y^{da})$ has $\ell$-adic valuation $v_\ell(m)$. This proves the claim.

    Choose $j \in \supp g_0$ such that $\ell^\kappa \nmid j$. Then $j > 0$ and
    \[
        v_\ell\left(\frac{j}{d}\right) = v_\ell(j) - \kappa < 0.
    \]
    Since $j/d \in \supp g \subseteq M$, the denominator bounds imply that $j/d \ge \varepsilon$, and therefore $\deg g \ge \varepsilon$. Lemma~\ref{lem:degree} now proves the result.
\end{proof}

We conclude this section with the following proposition, which we will use in Section~\ref{sec:grams} to handle the roots of unity.

\begin{prop} \label{prop:torsion}
    Let $F$ be a field, let $M$ be a rank-one torsion-free reduced monoid, and let $b \in M \setminus \{0\}$. Suppose that, for every $m \in \nn$, there exist $\kappa \in \nn$, $\varepsilon \in \qq_{> 0}$, a prime $\ell \ne \charac F$ with $\ell \nmid m$, and $a \in M$ satisfying the following conditions.
    \begin{enumerate}
        \item The prime $\ell$ satisfies the $(\kappa, \varepsilon)$-denominator bounds on $M$.
        \smallskip

        \item The element $a$ satisfies $v_\ell(a) = -\kappa$.
        \smallskip

        \item The quotient $b/a$ belongs to $\nn$ and satisfies $v_\ell(b/a) \le \kappa$.
    \end{enumerate}
    Then $h(x^b)$ is a product of irreducibles in $F[M]$ for every nonconstant irreducible $h \in F[y]$ having a root that is a root of unity.
\end{prop}

\begin{proof}
    Let $h \in F[y]$ be a nonconstant irreducible polynomial having a root that is a root of unity. By Lemma~\ref{lem:root-orders}, all roots of $h$ have a common order $m \in \nn$. Choose $\kappa$, $\varepsilon$, $\ell$, and $a$ as in the hypothesis, and set $q := b/a$, which belongs to $\nn$ by condition~(3). Factor $h(y^q)$ into irreducibles over $F$. Let $g$ be an irreducible factor of $h(y^q)$, and let $\beta$ be a root of $g$. Then $\beta^q$ has order $m$. In particular, $\beta$ is a root of unity, and Lemma~\ref{lem:root-orders} gives a common order $w \in \nn$ for the roots of $g$. Since $w/\gcd(w, q) = m$ and $\ell \nmid m$, it follows that
    \[
        v_\ell(w) \le v_\ell(q) \le \kappa.
    \]
    Lemma~\ref{lem:torsion-local} shows that $g(x^a)$ is a product of irreducibles in $F[M]$. Since $b = qa$, substituting $y = x^a$ into the factorization of $h(y^q)$, with multiplicities retained, expresses $h(x^b)$ as a product whose factors are products of irreducibles in $F[M]$, which proves the result.
\end{proof}

\bigskip
\section{Generalized Grams Monoids}
\label{sec:grams}

Throughout this section, $(d_n)_{n \ge 1}$ and $(r_n)_{n \ge 1}$ satisfy the hypotheses of Theorem~\ref{thm:positive}. We set $a_n := 1/(d_n r_n)$ for every $n \in \nn$, and we also set
\[
    M := \langle a_n : n \in \nn \rangle \quad \text{and} \quad B := \bigcup_{n \ge 1} \frac{1}{d_n} \nn_0.
\]
We call a monoid \emph{cyclic} if it is generated by one element. Since $d_n \mid d_{n+1}$ for every $n \in \nn$, the sequence $((1/d_n) \nn_0)_{n \ge 1}$ of cyclic monoids is ascending under inclusion, so $B$ is a submonoid of $\qq_{\ge 0}$. Moreover, $b' - b \in B$ whenever $b, b' \in B$ and $b' \ge b$. Since $r_n a_n = 1/d_n$ for every $n \in \nn$, it follows that $B \subseteq M$.

The next two lemmas describe how the elements of $M$ can be written in terms of the generating set $\{a_n : n \in \nn\}$ and how such expressions behave under addition.

\begin{lemma} \label{lem:canonical}
    Each $s \in M$ admits a unique expression
    \[
        s = \nu(s) + \sum_{n \ge 1} c_n(s) a_n,
    \]
    where $\nu(s) \in B$ and $c_n(s) \in \ldb 0, r_n - 1 \rdb$ for every $n \in \nn$, with all but finitely many coefficients $c_n(s)$ equal to zero. For each $s \in M$, we call this expression the \emph{canonical expression} for $s$. In addition, the following statements hold for every $i \in \nn$.
    \begin{enumerate}
        \item Every prime $\ell \mid r_i$ satisfies the $(v_\ell(r_i), a_i)$-denominator bounds on $M$.
        \smallskip

        \item For all $s \in M$, the equality $c_i(s) = 0$ holds if and only if $v_\ell(s) \ge 0$ for every prime $\ell \mid r_i$.
    \end{enumerate}
\end{lemma}

\begin{proof}
    Let $s \in M$, and write $s = \sum_n k_n a_n$, where $k_n \in \nn_0$ for every $n \in \nn$ and $k_n = 0$ for all but finitely many $n \in \nn$. For every $n \in \nn$, use division with remainder to write $k_n = u_n r_n + c_n$, where $u_n, c_n \in \nn_0$ and $c_n < r_n$. Then
    \[
        s = \sum_n \frac{u_n}{d_n} + \sum_n c_n a_n,
    \]
    and the first sum belongs to $B$. This proves existence.

    For uniqueness, suppose that $\nu + \sum_n c_n a_n$ and $\nu' + \sum_n c_n' a_n$ are equal expressions of the required form, where $\nu, \nu' \in B$ and $c_n, c_n' \in \ldb 0, r_n - 1 \rdb$ for every $n \in \nn$. Fix $i \in \nn$ and a prime $\ell \mid r_i$. Every element of $B - B$ has nonnegative $\ell$-adic valuation, and $v_\ell(a_n) = 0$ for every $n \in \nn \setminus \{i\}$. Thus, it follows from the equality
    \[
        (c_i - c_i') a_i = \nu' - \nu + \sum_{n \ne i} (c_n' - c_n) a_n
    \]
    that $(c_i - c_i') a_i$ has nonnegative $\ell$-adic valuation. If $c_i \ne c_i'$, it follows that $v_\ell(c_i - c_i') \ge v_\ell(r_i)$. Applying this to every prime divisor of $r_i$ gives $r_i \mid c_i - c_i'$. Since $|c_i - c_i'| < r_i$, we obtain $c_i = c_i'$. This holds for every $i \in \nn$, and so $\nu = \nu'$.

    Now fix $i \in \nn$.

    (1) Let $\ell$ be a prime with $\ell \mid r_i$. The only generator of $M$ with negative $\ell$-adic valuation is $a_i$, and $v_\ell(a_i) = -v_\ell(r_i)$. Hence Lemma~\ref{lem:finite-denominators} gives the stated denominator bounds.
    \smallskip

    (2) Let $s \in M$. If $c_i(s) = 0$, every summand in the canonical expression for $s$ has nonnegative $\ell$-adic valuation for every prime $\ell \mid r_i$. Conversely, suppose that $0 < c_i(s) < r_i$. Then we can take a prime $\ell \mid r_i$ such that $v_\ell(c_i(s)) < v_\ell(r_i)$. The summand $c_i(s) a_i$ then has negative $\ell$-adic valuation, while all other summands have nonnegative $\ell$-adic valuation. Remark~\ref{rem:valuation} gives $v_\ell(s) < 0$.
\end{proof}

\begin{lemma} \label{lem:no-carries}
    Let $s \in M$ be such that $\nu(s) = 0$, and suppose that $s = s_1 + \cdots + s_k$, where $s_1, \ldots, s_k \in M \setminus \{0\}$. Then $\nu(s_j) = 0$ for every $j \in \ldb 1, k \rdb$ and $\sum_{j = 1}^k c_n(s_j) = c_n(s)$ for every $n \in \nn$. Consequently, $k \le \sum_n c_n(s)$.
\end{lemma}

\begin{proof}
    Let $u, w \in M$, and write $c_n(u) + c_n(w) = \delta_n r_n + \rho_n$ for every $n \in \nn$, where $\delta_n \in \{0, 1\}$ and $\rho_n \in \ldb 0, r_n - 1 \rdb$. Uniqueness in Lemma~\ref{lem:canonical} gives
    \[
        \nu(u + w) = \nu(u) + \nu(w) + \sum_n \frac{\delta_n}{d_n} \quad \text{and} \quad c_n(u + w) = \rho_n
    \]
    for every $n \in \nn$. Suppose that $\nu(u + w) = 0$. Then all the nonnegative summands in the first equality vanish. Hence $\nu(u) = \nu(w) = 0$ and $\delta_n = 0$ for every $n \in \nn$, so $c_n(u) + c_n(w) = \rho_n = c_n(u + w)$ for every $n \in \nn$. Since $\nu(s) = 0$, induction on $k$ gives the stated identities. For every $j \in \ldb 1, k \rdb$, the element $s_j$ is nonzero and satisfies $\nu(s_j) = 0$, so $c_n(s_j) > 0$ for some $n \in \nn$. Therefore
    \[
        k \le \sum_{j = 1}^k \sum_n c_n(s_j) = \sum_n c_n(s). \qedhere
    \]
\end{proof}

As a first consequence, we determine the atoms of $M$.

\begin{corollary} \label{cor:M-atomic}
    The atoms of $M$ are precisely the elements $a_n$ with $n \in \nn$. In particular, $M$ is atomic.
\end{corollary}

\begin{proof}
    Fix $n \in \nn$. The canonical expression for $a_n$ has $\nu(a_n) = 0$ and $c_n(a_n) = 1$, with all other coefficients zero. Lemma~\ref{lem:no-carries} shows that $a_n$ cannot be a sum of two nonzero elements of $M$, and so $a_n$ is an atom of $M$. The atoms $a_n$ with $n \in \nn$ generate $M$, and every atom of a monoid generated by nonzero elements must be one of its generators.
\end{proof}

In the next three propositions, we determine the elements of $M$ satisfying the ACCP and we establish the properties of $M$ and of its monoid algebras stated in parts~(1) and~(2) of Theorem~\ref{thm:positive}.

\begin{prop} \label{prop:element-accp}
    An element $s \in M$ satisfies the ACCP in $M$ if and only if $\nu(s) = 0$.
\end{prop}

\begin{proof}
    Let $s \in M$, and suppose first that $\nu(s) = 0$. If $u \in M$ and $u \mid_M s$, Lemma~\ref{lem:no-carries}, with the zero summands handled separately, gives $\nu(u) = 0$ and $0 \le c_n(u) \le c_n(s)$ for every $n \in \nn$. Thus, $s$ has at most $\prod_n (c_n(s) + 1)$ divisors, a finite number. Every principal ideal in an ascending chain of principal ideals beginning at $s + M$ is generated by such a divisor. Therefore every such ascending chain of principal ideals stabilizes.

    Suppose now that $\nu(s) > 0$, and write $\nu(s) = m/d_i$ for some $i, m \in \nn$. Choose a strictly increasing sequence $(j_k)_{k \ge 1}$ of positive integers with $j_1 = i$ such that $d_{j_k} < d_{j_{k+1}}$ for every $k \in \nn$, and set
    \[
        u_k := \sum_n c_n(s) a_n + \frac{m}{d_{j_k}}
    \]
    for every $k \in \nn$. Then $u_1 = s$ and
    \[
        u_k - u_{k+1} = \frac{m(d_{j_{k+1}}/d_{j_k} - 1)}{d_{j_{k+1}}} \in B \setminus \{0\}
    \]
    for every $k \in \nn$. Hence $s + M = u_1 + M \subsetneq u_2 + M \subsetneq \cdots$ is a strictly ascending chain of inclusions, and so $s$ does not satisfy the ACCP in $M$.
\end{proof}

\begin{prop} \label{prop:M-almost}
    The monoid $M$ satisfies the almost ACCP but not the ACCP.
\end{prop}

\begin{proof}
    Let $S \subseteq M$ be finite and nonempty, and choose $s_0 \in S$ with $\nu(s_0) = \min_{s \in S} \nu(s)$. Set $b := \nu(s_0)$. Then
    \[
        s - b = (\nu(s) - b) + \sum_n c_n(s) a_n \in M
    \]
    for every $s \in S$ because $\nu(s) - b \in B$. Thus, $b$ is a common divisor of $S$. Uniqueness of the canonical expression gives $\nu(s_0 - b) = 0$, so Proposition~\ref{prop:element-accp} shows that $s_0 - b$ satisfies the ACCP in $M$. This proves that $M$ satisfies the quasi-ACCP, and Corollary~\ref{cor:M-atomic} shows that $M$ is atomic. Finally, a strictly decreasing subsequence of $(1/d_n)_{n \ge 1}$ has all consecutive differences in $B$, so Lemma~\ref{lem:descending} shows that $M$ does not satisfy the ACCP.
\end{proof}

\begin{prop} \label{prop:FM-no-quasi}
    For every field $F$, the monoid algebra $F[M]$ fails the quasi-ACCP, and hence also fails the almost ACCP and the ACCP.
\end{prop}

\begin{proof}
    Let $F$ be a field. Choose a strictly increasing sequence $(j_k)_{k \ge 0}$ of positive integers such that $d_{j_k} < d_{j_{k+1}}$ for every $k \in \nn_0$. For every $k \in \nn_0$, set $b_k := 1/d_{j_k}$, which belongs to $B \subseteq M$. Since $b_k/b_{k+1} = d_{j_{k+1}}/d_{j_k} \in \nn_{\ge 2}$ for every $k \in \nn_0$, Proposition~\ref{prop:no-quasi} applies to the sequence $(b_k)_{k \ge 0}$.
\end{proof}

Before turning to the atomicity of $F[M]$, we illustrate the results obtained so far in the classical Grams monoid.

\begin{example} \label{ex:canonical}
    Suppose that $M$ is the classical Grams monoid; that is, $d_n = 2^{n-1}$ and $r_n$ is the $n$th odd prime for every $n \in \nn$. Then $(a_1, a_2, a_3) = (1/3, 1/10, 1/28)$, while $B = \zz[1/2]_{\ge 0}$.

    First, consider the element $5/3 = 5a_1$. Since $3a_1 = 1 \in B$, the canonical expression for $5/3$ is $5/3 = 1 + 2a_1$, so $\nu(5/3) = 1$. By Proposition~\ref{prop:element-accp}, the element $5/3$ does not satisfy the ACCP in $M$. Indeed, the proof of that proposition yields the strictly ascending chain of inclusions
    \[
        \frac{5}{3} + M \subsetneq \Bigl( \frac{2}{3} + \frac{1}{2} \Bigr) + M \subsetneq \Bigl( \frac{2}{3} + \frac{1}{4} \Bigr) + M \subsetneq \cdots.
    \]

    Second, consider the element $29/30 = 2a_1 + 3a_2$. This is its canonical expression, so $\nu(29/30) = 0$, and $29/30$ satisfies the ACCP in $M$ by Proposition~\ref{prop:element-accp}. In fact, the divisors of $29/30$ in $M$ are the twelve elements $c a_1 + c' a_2$ with $c \in \ldb 0, 2 \rdb$ and $c' \in \ldb 0, 3 \rdb$. Moreover, Lemma~\ref{lem:no-carries} implies that every expression of $29/30$ as a sum of atoms of $M$ consists of two copies of $a_1$ and three copies of $a_2$.

    Finally, the element $1$ behaves differently: since $d_n r_n a_n = 1$ for every $n \in \nn$, the element $1$ can be written as a sum of $d_n r_n$ copies of the atom $a_n$. Hence $1$ is a sum of $3$ atoms, a sum of $10$ atoms, a sum of $28$ atoms, and so on, which is consistent with $\nu(1) = 1$. \hfill $\blacksquare$
\end{example}

For a field $F$, we next reduce the atomicity of $F[M]$ to the factorization of elements of $F[B]$ inside $F[M]$; the irreducible factors are taken in $F[M]$. We start with the following decomposition lemma.

\begin{lemma} \label{lem:module}
    Let $F$ be a field, let $I \subseteq \nn$ be finite, and set
    \[
        M_I := B + \langle a_n : n \notin I \rangle \quad \text{and} \quad T_I := \left\{ \sum_{i \in I} c_i a_i : c_i \in \ldb 0, r_i - 1 \rdb \text{ for every } i \in I \right\}.
    \]
    An element $s \in M$ belongs to $M_I$ if and only if $c_i(s) = 0$ for every $i \in I$. Moreover,
    \[
        M = \coprod_{b \in T_I} (b + M_I) \quad \text{and} \quad F[M] = \bigoplus_{b \in T_I} x^b F[M_I],
    \]
    where the second equality is a decomposition of $F[M_I]$-modules.
\end{lemma}

\begin{proof}
    Let $s \in M$. If $c_i(s) = 0$ for every $i \in I$ then the canonical expression for $s$ places $s$ in $M_I$. Conversely, suppose that $s \in M_I$, and take an expression $s = \beta + \sum_{n \notin I} k_n a_n$, where $\beta \in B$ and $k_n \in \nn_0$ for every $n \in \nn \setminus I$, and reduce each coefficient $k_n$ modulo $r_n$. The resulting canonical expression has zero coefficients at every index in $I$.

    Let $s \in M$, and set $b := \sum_{i \in I} c_i(s) a_i \in T_I$. Then $s - b \in M_I$, so the sets $b' + M_I$ with $b' \in T_I$ cover $M$. If $b' \in T_I$ and $u \in M_I$ then the coefficients indexed by $I$ in the canonical expression for $b' + u$ are exactly those defining $b'$. Uniqueness in Lemma~\ref{lem:canonical} therefore makes the union disjoint. Taking the corresponding monomial spans gives the module decomposition.
\end{proof}

The following two propositions carry out the reduction.

\begin{prop} \label{prop:primitive}
    Let $F$ be a field, let $I \subseteq \nn$ be finite, and use the notation of Lemma~\ref{lem:module}. For every $b \in T_I$, let $g_b, u_b \in F[M_I]$, and suppose that $\sum_{b \in T_I} u_b g_b = 1$. Then the element
    \[
        f := \sum_{b \in T_I} x^b g_b
    \]
    is a unit or a product of irreducibles in $F[M]$.
\end{prop}

\begin{proof}
    First, every divisor of $f$ that belongs to $F[M_I]$ is a unit. Indeed, let $h \in F[M_I]$ and $h' \in F[M]$ be such that $f = h h'$, and use Lemma~\ref{lem:module} to write $h' = \sum_{b \in T_I} x^b h_b$, where $h_b \in F[M_I]$ for every $b \in T_I$. Comparing components gives $g_b = h h_b$ for every $b \in T_I$, and hence
    \[
        1 = \sum_{b \in T_I} u_b g_b = h \sum_{b \in T_I} u_b h_b.
    \]
    The identity $\sum_{b \in T_I} u_b g_b = 1$ also ensures that $f \ne 0$. If $I$ is empty then $M_I = M$ and $f$ is a unit by the preceding argument.

    Assume that $I$ is nonempty and set $\varepsilon := \min_{i \in I} a_i$, which is positive. Let $z \in F[M] \setminus \{0\}$ be a divisor of $f$ in $F[M]$ such that $\deg z < \varepsilon$. Then Lemma~\ref{lem:canonical}(1) and Corollary~\ref{cor:small-support} imply that $v_\ell(s) \ge 0$ for every $s \in \supp z$, every $i \in I$, and every prime $\ell$ with $\ell \mid r_i$. Lemma~\ref{lem:canonical}(2) then gives $c_i(s) = 0$ for every $s \in \supp z$ and every $i \in I$. Thus, $z \in F[M_I]$ by Lemma~\ref{lem:module}, so $z$ is a unit. Every nonconstant divisor of $f$ therefore has degree at least $\varepsilon$. If $f$ is constant then $f$ is a unit, because $f \ne 0$; otherwise Lemma~\ref{lem:degree} shows that $f$ is a product of irreducibles.
\end{proof}

\begin{prop} \label{prop:reduction}
    Let $F$ be a field. If every nonzero nonunit of $F[B]$ is a product of irreducibles in $F[M]$ then $F[M]$ is atomic.
\end{prop}

\begin{proof}
    Suppose that every nonzero nonunit of $F[B]$ is a product of irreducibles in $F[M]$. Let $f \in F[M]$ be a nonzero nonunit, and set
    \[
        I := \{i \in \nn : c_i(s) > 0 \text{ for some } s \in \supp f\}.
    \]
    This set is finite. In the decomposition $f = \sum_{b \in T_I} x^b f_b$ from Lemma~\ref{lem:module}, where $f_b \in F[M_I]$ for every $b \in T_I$, the choice of $I$ ensures that $f_b \in F[B]$ for every $b \in T_I$. Choose $n \in \nn$ such that all the elements $f_b$ belong to the polynomial ring $R_n := F[(1/d_n)\nn_0]$. Let $w \in R_n$ be a greatest common divisor of the elements $f_b$ in $R_n$, and write $f_b = w g_b$ with $g_b \in R_n$ for every $b \in T_I$. At least one of the elements $f_b$ is nonzero, so $w \ne 0$. Since $R_n$ is a principal ideal domain, there exist elements $u_b \in R_n$, for $b \in T_I$, such that $\sum_{b \in T_I} u_b g_b = 1$.

    By Proposition~\ref{prop:primitive}, the element $\sum_{b \in T_I} x^b g_b$ is a unit or a product of irreducibles in $F[M]$. The same holds for $w \in F[B]$ by our assumption. Since $f$ is a nonunit, at least one of the two factors in the equality $f = w \sum_{b \in T_I} x^b g_b$ is a nonunit, and so $f$ is a product of irreducibles in $F[M]$.
\end{proof}

As a consequence of Lemma~\ref{lem:no-carries}, the following corollary bounds the lengths of the factorizations of certain elements of $F[M]$.

\begin{corollary} \label{cor:zero-base-degree}
    Let $F$ be a field, and let $f \in F[M]$ be a nonzero nonunit. If $\nu(\deg f) = 0$ then $f$ is a product of irreducibles. More precisely, every factorization of $f$ into nonunits has length at most $\sum_n c_n(\deg f)$.
\end{corollary}

\begin{proof}
    Suppose that $\nu(\deg f) = 0$, and let $f = f_1 \cdots f_k$ be a factorization of $f$, where $f_1, \ldots, f_k$ are nonunits of $F[M]$. Then $\deg f_j$ is positive for every $j \in \ldb 1, k \rdb$, and
    \[
        \deg f = \sum_{j = 1}^k \deg f_j.
    \]
    Lemma~\ref{lem:no-carries} gives $k \le \sum_n c_n(\deg f)$, which is the asserted bound. A factorization of $f$ into nonunits of maximal length must consist of irreducibles.
\end{proof}

The next example shows how the reduction carried out in Proposition~\ref{prop:reduction} and the bound in Corollary~\ref{cor:zero-base-degree} work in a concrete case.

\begin{example} \label{ex:reduction}
    Let $F$ be a field, and suppose that $M$ is the classical Grams monoid, so that $a_1 = 1/3$ and $a_2 = 1/10$. Consider the following element of $F[M]$:
    \[
        f := x^{1/3} + x^{1/10} - x^{4/3} - x^{11/10}.
    \]
    The canonical expressions for the exponents $4/3$ and $11/10$ are $1 + a_1$ and $1 + a_2$, respectively. Following the proof of Proposition~\ref{prop:reduction}, we obtain $I = \{1, 2\}$ and the decomposition $f = x^{a_1}(1 - x) + x^{a_2}(1 - x)$, whose two nonzero components equal $1 - x \in F[B]$. Their greatest common divisor is $1 - x$, and so
    \[
        f = (1 - x) \bigl( x^{1/3} + x^{1/10} \bigr).
    \]
    The second factor has degree $1/3 = a_1$, and $\nu(a_1) = 0$. Thus, Corollary~\ref{cor:zero-base-degree} shows that every factorization of $x^{1/3} + x^{1/10}$ into nonunits has length $1$; that is, $x^{1/3} + x^{1/10}$ is irreducible in $F[M]$.

    The first factor belongs to $F[B]$, and this is where the difficulty lies. On the one hand, for every $k \in \nn$, the equality
    \[
        1 - x = \bigl( 1 - x^{1/2^k} \bigr) \prod_{j = 1}^k \bigl( 1 + x^{1/2^j} \bigr)
    \]
    expresses $1 - x$ as a product of $k + 1$ nonunits of $F[M]$, so the lengths of the factorizations of $1 - x$ into nonunits are unbounded. On the other hand, the equality
    \[
        1 - x = \bigl( 1 - x^{1/3} \bigr) \bigl( 1 + x^{1/3} + x^{2/3} \bigr)
    \]
    also holds in $F[M]$. The degrees of the two factors on its right-hand side are $a_1$ and $2a_1$, and $\nu(a_1) = \nu(2a_1) = 0$. By Corollary~\ref{cor:zero-base-degree}, the factor $1 - x^{1/3}$ is irreducible, while the factor $1 + x^{1/3} + x^{2/3}$ is either irreducible or a product of two irreducibles. Hence $1 - x$, and therefore $f$, is a product of irreducibles in $F[M]$, and this holds for every field $F$. \hfill $\blacksquare$
\end{example}

The last ingredient we need is the following lemma, which allows us to apply Proposition~\ref{prop:torsion} to the element $1/d_n$ for every $n \in \nn$.

\begin{lemma} \label{lem:choose-prime}
    For every field $F$ and every $n \in \nn$, the element $1/d_n$ satisfies the hypothesis of Proposition~\ref{prop:torsion}.
\end{lemma}

\begin{proof}
    Let $F$ be a field, and fix $n, m \in \nn$. The sets of prime divisors of the terms of the sequence $(r_i)_{i \ge 1}$ are nonempty and pairwise disjoint. Hence there exist $j \in \nn_{\ge n}$ and a prime $\ell$ such that $\ell \mid r_j$, $\ell \nmid m$, and $\ell \ne \charac F$. Set $\kappa := v_\ell(r_j)$ and $\varepsilon := a_j$, and take $a := a_j$. Lemma~\ref{lem:canonical}(1) gives the required denominator bounds, and $v_\ell(a) = -\kappa$. Finally, we see that
    \[
        \frac{1/d_n}{a_j} = \frac{d_j}{d_n} r_j \in \nn \quad \text{and} \quad v_\ell\left(\frac{d_j}{d_n} r_j\right) = \kappa,
    \]
    because $\ell \nmid d_i$ for every $i \in \nn$.
\end{proof}

\medskip
\subsection{Finitely Generated Extensions of \texorpdfstring{$\qq$}{Q} and of Algebraic Extensions of Finite Fields}

We first consider the finitely generated extensions of $\qq$ and of the algebraic extensions of finite fields. The following proposition verifies the hypothesis of Proposition~\ref{prop:reduction} for each such field.

\begin{prop} \label{prop:arithmetic-fields}
    Let $k$ be a field that is either $\qq$ or algebraic over a finite field, and let $F$ be a finitely generated field extension of $k$. Then every nonzero nonunit of $F[B]$ is a product of irreducibles in $F[M]$.
\end{prop}

\begin{proof}
    Let $f \in F[B]$ be a nonzero nonunit. Since the cyclic monoids defining $B$ are nested, there is $n \in \nn$ such that $f \in F[(1/d_n)\nn_0]$. Factor $\phi_{d_n}(f)$ in $F[y]$ and substitute back to obtain
    \[
        f = c x^{\ord f} \prod_{i = 1}^m h_i(x^{1/d_n}),
    \]
    where $c \in F^\times$ and $m \in \nn_0$, and $h_i \in F[y]$ is nonconstant and irreducible with $h_i(0) \ne 0$ for every $i \in \ldb 1, m \rdb$. The monomial $x^{\ord f}$ is a unit or a product of irreducibles by Corollary~\ref{cor:M-atomic}. It therefore suffices to prove that $h_i(x^{1/d_n})$ is a product of irreducibles in $F[M]$ for every $i \in \ldb 1, m \rdb$.

    Fix $i \in \ldb 1, m \rdb$. If a root of $h_i$ is a root of unity, Lemma~\ref{lem:choose-prime} and Proposition~\ref{prop:torsion} give the required factorization. Otherwise, when $k = \qq$, apply Corollary~\ref{cor:non-torsion}(1). When $k$ is algebraic over a finite field, every nonzero element algebraic over $k$ lies in a finite field and is therefore a root of unity. Thus, all roots of $h_i$ are transcendental over $k$, and Corollary~\ref{cor:non-torsion}(2) applies. In all cases, $h_i(x^{1/d_n})$ is a product of irreducibles in $F[M]$, which completes the proof.
\end{proof}

\medskip
\subsection{Finitely Generated Extensions of Algebraically Closed and Real Closed Fields}

We now turn to the finitely generated extensions of algebraically closed fields and of real closed fields. The following proposition is the analogue of Proposition~\ref{prop:arithmetic-fields} for these fields.

\begin{prop} \label{prop:closed-fields}
    Let $k$ be an algebraically closed or real closed field, and let $F$ be a finitely generated field extension of $k$. Then every nonzero nonunit of $F[B]$ is a product of irreducibles in $F[M]$.
\end{prop}

\begin{proof}
    As in the proof of Proposition~\ref{prop:arithmetic-fields}, it suffices to prove that $h(x^{1/d_n})$ is a product of irreducibles in $F[M]$ for every $n \in \nn$ and every nonconstant irreducible polynomial $h \in F[y]$ with $h(0) \ne 0$. Let $n \in \nn$, and let $h \in F[y]$ be a nonconstant irreducible polynomial with $h(0) \ne 0$. If every root of $h$ is transcendental over $k$, Corollary~\ref{cor:non-torsion}(2) applies.

    Suppose that a root $\alpha$ of $h$ is algebraic over $k$. Its minimal polynomial $\mu \in k[y]$ has degree at most two, and $h \mid_{F[y]} \mu$. Hence all roots of $h$ are algebraic over $k$. Choose $j \in \nn_{\ge n}$ with $r_j > 2$, which is possible because the terms of the sequence $(r_i)_{i \ge 1}$ are pairwise coprime and greater than $1$. Set $q := (d_j/d_n) r_j$, and factor $h(y^q)$ into irreducibles over $F$.

    Let $g \in F[y]$ be one of these irreducible factors, and let $\beta$ be a root of $g$. Since $\beta^q$ is a root of $h$, the element $\beta$ is algebraic over $k$. Every algebraic extension of $k$ generated by one element has degree at most two. Therefore
    \[
        1 \le \deg g = [F(\beta) : F] \le [k(\beta) : k] \le 2 < r_j.
    \]
    Since $\deg g(x^{a_j}) = (\deg g) a_j$ and $1 \le \deg g < r_j$, uniqueness in Lemma~\ref{lem:canonical} gives $\nu(\deg g(x^{a_j})) = 0$, so Corollary~\ref{cor:zero-base-degree} shows that $g(x^{a_j})$ is a product of irreducibles in $F[M]$. Substituting $y = x^{a_j}$ into the factorization of $h(y^q)$ proves the same for $h(x^{1/d_n})$.
\end{proof}

We are now in a position to prove Theorem~\ref{thm:positive}, which we restate here for the convenience of the reader.

\begin{reptheorem}{thm:positive}
    Let $(d_n)_{n \ge 1}$ be an unbounded sequence of positive integers such that $d_n \mid d_{n+1}$ for every $n \in \nn$, and let $(r_n)_{n \ge 1}$ be a sequence of pairwise coprime integers greater than $1$ such that $\gcd(r_i, d_j) = 1$ for every $i, j \in \nn$. Let $M$ be the submonoid of $\qq_{\ge 0}$ generated by the set $\{1/(d_n r_n) : n \in \nn\}$; that is,
    \[
        M = \left\langle \frac{1}{d_n r_n} : n \in \nn \right\rangle.
    \]
    Then the following statements hold.
    \begin{enumerate}
        \item The monoid $M$ is atomic and satisfies the almost ACCP, but not the ACCP.
        \smallskip

        \item For every field $F$, the monoid algebra $F[M]$ fails the quasi-ACCP, and hence also fails the almost ACCP and the ACCP.
        \smallskip

        \item The monoid algebra $F[M]$ is atomic whenever $F$ is a finitely generated extension of a field $k$ that is $\qq$, algebraic over a finite field, algebraically closed, or real closed.
    \end{enumerate}
\end{reptheorem}

\begin{proof}
    (1) This follows from Corollary~\ref{cor:M-atomic} and Proposition~\ref{prop:M-almost}.
    \smallskip

    (2) This is Proposition~\ref{prop:FM-no-quasi}.
    \smallskip

    (3) Let $F$ be a finitely generated extension of a field $k$ that is $\qq$, algebraic over a finite field, algebraically closed, or real closed. Propositions~\ref{prop:arithmetic-fields} and~\ref{prop:closed-fields} show that every nonzero nonunit of $F[B]$ is a product of irreducibles in $F[M]$. Proposition~\ref{prop:reduction} then gives the atomicity of $F[M]$.

    The special cases listed in the introduction after the statement of Theorem~\ref{thm:positive} follow by taking $k$ to be $\qq$, the field $F$ itself, $\cc$, or $\rr$, as appropriate.
\end{proof}

We illustrate Theorem~\ref{thm:positive} with the following example, in which the terms of the sequence $(d_n)_{n \ge 1}$ are not prime powers.

\begin{example} \label{ex:composite}
    Let $(q_n)_{n \ge 1}$ be a strictly increasing sequence of primes different from $2$ and $3$, and let $(e_n)_{n \ge 1}$ be a sequence of positive integers. Taking $d_n = 6^n$ and $r_n = q_n^{e_n}$ for every $n \in \nn$ gives
    \[
        M = \left\langle \frac{1}{6^n q_n^{e_n}} : n \in \nn \right\rangle.
    \]
    For every field $F$, the algebra $F[M]$ fails the quasi-ACCP. Moreover, $F[M]$ is atomic for every field $F$ covered by Theorem~\ref{thm:positive}(3). Examples include the finite extensions of the field of rational functions in finitely many algebraically independent variables over each of the following fields: a finite field, an algebraic closure of a finite field, $\cc$, and $\rr$. No restriction relating the characteristic of the field to $6$ or to the terms of the sequence $(q_n)_{n \ge 1}$ is needed. \hfill $\blacksquare$
\end{example}

\medskip
\subsection{An Alternative Argument over a Finite Prime Field}

We give an alternative proof for a more restricted family. It uses finite-field factor degrees and Corollary~\ref{cor:zero-base-degree}, without the root-degree estimates of Lemma~\ref{lem:radical-degree}. Throughout this subsection, we let $p$ be a prime, and we assume that $r_n$ is prime and $d_n = p^n$ for every $n \in \nn$. Thus, $B = \zz[1/p]_{\ge 0}$ and $r_n \ne p$ for every $n \in \nn$. Combined with Proposition~\ref{prop:reduction}, the next proposition shows that $\F_p[M]$ is atomic under its hypothesis.

\begin{prop} \label{prop:alternative}
    Suppose that for every $L \in \nn$, there exist infinitely many $n \in \nn$ such that $r_n \equiv 1 \pmod{L}$. Then every nonzero nonunit of $\F_p[B]$ is a product of irreducibles in $\F_p[M]$.
\end{prop}

\begin{proof}
    Let $f \in \F_p[B]$ be a nonzero nonunit. Since $B$ contains every nonnegative difference of its elements, the quotient $f/x^{\ord f}$ belongs to $\F_p[B]$. The monomial $x^{\ord f}$ is a unit or a product of irreducibles. Write
    \[
        \frac{f}{x^{\ord f}} = c \, g(x^{1/p^k}),
    \]
    where $k \in \nn_0$ and $c \in \F_p^\times$, and the polynomial $g \in \F_p[y]$ is monic with $g(0) \ne 0$. If $g = 1$ then the proof is complete, so we assume that $\deg g > 0$.

    Let $\alpha_1, \ldots, \alpha_t$ be the distinct roots of $g$ in an algebraic closure $\overline{\F_p}$ of $\F_p$. For every $i \in \ldb 1, t \rdb$, let $m_i$ be the multiplicative order of $\alpha_i$. Set
    \[
        L := \lcm\{[\F_p(\alpha_i) : \F_p] : i \in \ldb 1, t \rdb\}.
    \]
    Choose $n \in \nn_{\ge k}$ such that $r_n \equiv 1 \pmod{L}$ and $r_n > \max\{m_1, \ldots, m_t\}$. Such a choice is possible because the terms of the sequence $(r_j)_{j \ge 1}$ are distinct primes and infinitely many of them are congruent to $1$ modulo $L$. Set $r := r_n$.

    We claim that every irreducible factor of $g(y^r)$ in $\F_p[y]$ has degree at most $r - 1$. Let $\beta \in \overline{\F_p}$ be a root of $g(y^r)$. Then $\beta^r = \alpha_i$ for some $i \in \ldb 1, t \rdb$, so $\beta^{r m_i} = 1$. Since $[\F_p(\alpha_i) : \F_p] \mid r - 1$, we have $m_i \mid p^{r-1} - 1$. Fermat's little theorem also gives $r \mid p^{r-1} - 1$. The inequality $r > m_i$ implies that $\gcd(r, m_i) = 1$, and hence $r m_i \mid p^{r-1} - 1$. It follows that $\beta \in \F_{p^{r-1}}$. Therefore the minimal polynomial of $\beta$ over $\F_p$ has degree dividing $r - 1$, which proves the claim. This argument includes the case $m_i = 1$.

    Factor $g(y^r) = \prod_{j = 1}^w h_j(y)^{e_j}$, where $h_1, \ldots, h_w \in \F_p[y]$ are distinct monic irreducibles and $e_1, \ldots, e_w \in \nn$. By the claim,
    \[
        1 \le \deg h_j \le r - 1 \quad \text{and} \quad \nu\bigl(\deg h_j(x^{a_n})\bigr) = 0
    \]
    for every $j \in \ldb 1, w \rdb$. Corollary~\ref{cor:zero-base-degree} shows that $h_j(x^{a_n})$ is a product of irreducibles in $\F_p[M]$ for every $j \in \ldb 1, w \rdb$. Since the coefficients of $g$ lie in $\F_p$ and $a_n = 1/(p^n r)$, the Frobenius endomorphism gives
    \[
        g(x^{1/p^k}) = g\bigl((x^{a_n})^r\bigr)^{p^{n-k}} = \prod_{j = 1}^w h_j(x^{a_n})^{e_j p^{n-k}}.
    \]
    Together with the scalar and monomial factors, this proves that $f$ is a product of irreducibles in $\F_p[M]$.
\end{proof}

\bigskip
\section{Non-Atomicity over Towers of Roots}
\label{sec:towers}

We now construct the coefficient fields in Theorems~\ref{thm:perfect} and~\ref{thm:tower}. The construction depends on a sequence $(d_n)_{n \ge 1}$ as in Theorem~\ref{thm:tower} and applies to every rank-one torsion-free reduced monoid containing $1/d_n$ for every $n \in \nn$.

We will use the following simple observation.

\begin{remark} \label{rem:no-atoms}
    If a nonzero nonunit of an integral domain has no irreducible divisor then it has no factorization into irreducibles. Thus, the domain is not atomic.
\end{remark}

Fix an unbounded sequence $(d_n)_{n \ge 1}$ of positive integers satisfying $d_n \mid d_{n+1}$ for every $n \in \nn$, a field $C$, and an indeterminate $t$ over $C$. Set $d_0 := 1$. In an algebraic closure of $C(t)$, set $t_0 := t$ and, recursively for every $n \in \nn_0$, choose an element $t_{n+1}$ such that
\[
    t_{n+1}^{d_{n+1}/d_n} = t_n.
\]
Then $t_{n'}^{d_{n'}/d_n} = t_n$ for every $n, n' \in \nn_0$ with $n' \ge n$; in particular, $t_n^{d_n} = t$ for every $n \in \nn_0$. The fields $F_n := C(t_n)$, where $n \in \nn_0$, form an ascending chain, and their union
\[
    F := \bigcup_{n \ge 0} F_n
\]
is algebraic over $C(t)$ and has transcendence degree one over $C$.

A \emph{valuation} on a field $K$ is a surjective homomorphism $v \colon K^\times \to \Gamma$ to a totally ordered abelian group $\Gamma$, called the \emph{value group} of $v$, such that $v(a + b) \ge \min\{v(a), v(b)\}$ for all $a, b \in K^\times$ with $a + b \ne 0$. We again set $v(0) := +\infty$.

The next two lemmas provide a valuation on $F$ and an irreducibility criterion based on it.

\begin{lemma} \label{lem:tower-valuation}
    There is a valuation $v$ on $F$ with value group
    \[
        \Gamma := \bigcup_{n \ge 0} \frac{1}{d_n} \zz
    \]
    such that $v(c) = 0$ for all $c \in C^\times$ and $v(t_n) = 1/d_n$ for every $n \in \nn_0$.
\end{lemma}

\begin{proof}
    For every $n \in \nn_0$, let $v_n$ be the $t_n$-adic valuation on $F_n = C(t_n)$, normalized by $v_n(t_n) = 1$. Fix $n \in \nn_0$ and $c \in F_n^\times$, and write
    \[
        c = t_n^r \frac{a(t_n)}{b(t_n)},
    \]
    where $r \in \zz$ and $a, b \in C[y]$ satisfy $a(0) b(0) \ne 0$. Then $v_n(c) = r$. Substituting $t_n = t_{n+1}^{d_{n+1}/d_n}$ gives
    \[
        v_{n+1}(c) = \frac{d_{n+1}}{d_n} v_n(c).
    \]
    Thus, $v_{n+1}(c)/d_{n+1} = v_n(c)/d_n$ for every $n \in \nn_0$ and all $c \in F_n^\times$. Hence setting $v(c) := v_n(c)/d_n$ for every $n \in \nn_0$ and all $c \in F_n^\times$ gives a well-defined valuation $v$ on $F$, which satisfies $v(c) = 0$ for all $c \in C^\times$. Its image is contained in $\Gamma$ and contains $(1/d_n) \zz$ for every $n \in \nn_0$, since $v(t_n) = 1/d_n$. Hence its value group is exactly $\Gamma$.
\end{proof}

\begin{lemma} \label{lem:valuation-irreducible}
    Let $v$ and $\Gamma$ be as in Lemma~\ref{lem:tower-valuation}. Suppose that $m, s \in \nn$ are such that $m \mid r$ for every $r \in \zz$ with $r/(ms) \in \Gamma$. If $c \in F^\times$ satisfies $v(c) = 1/s$ then $y^m - c$ is irreducible in $F[y]$.
\end{lemma}

\begin{proof}
    Let $c \in F^\times$ satisfy $v(c) = 1/s$. By Chevalley's extension theorem~\cite[Section~3.1]{EP05}, the valuation $v$ extends to a valuation on an algebraic closure of $F$. The value group of every such extension is torsion-free and torsion modulo $\Gamma$, so it can be taken inside $\qq$. We fix such an extension and denote it also by $v$. Every root $\alpha$ of $y^m - c$ satisfies $v(\alpha) = 1/(ms)$. Suppose, by way of contradiction, that $y^m - c$ has a monic factor $g \in F[y]$ of degree $r \in \nn$ with $r < m$. The nonzero constant term of $g$ is, up to sign, the product of its $r$ roots counted with multiplicity. Therefore
    \[
        v(g(0)) = \frac{r}{ms} \in \Gamma.
    \]
    The hypothesis on $m$ and $s$ then implies that $m \mid r$, which contradicts the inequalities $0 < r < m$. The argument does not require separability.
\end{proof}

\medskip
\subsection{The Perfect Closure in Characteristic \texorpdfstring{$p$}{p}}

Let $p$ be a prime, and take $d_n = p^n$ for every $n \in \nn$ and $C = \F_p$. Then $t_{n+1}^p = t_n$ for every $n \in \nn_0$, and the group $\Gamma$ of Lemma~\ref{lem:tower-valuation} equals $\zz[1/p]$. The Frobenius endomorphism maps $F_{n+1}$ onto $F_n$ for every $n \in \nn_0$, so $F$ is perfect. Since $F/\F_p(t)$ is purely inseparable, the field $F$ is the perfect closure of $\F_p(t)$ in the chosen algebraic closure.

We are now ready to prove Theorem~\ref{thm:perfect}, which we restate here for the convenience of the reader.

\begin{reptheorem}{thm:perfect}
    Let $p$ be a prime, let $t$ be transcendental over $\F_p$, let $F$ be the perfect closure of $\F_p(t)$, and let $M_0$ be a rank-one torsion-free reduced monoid containing $\zz[1/p]_{\ge 0}$. Then $x + t$ has no irreducible divisor in $F[M_0]$. In particular, $F[M_0]$ is not atomic.
\end{reptheorem}

\begin{proof}
    Let $M_0$ be a rank-one torsion-free reduced monoid containing $\zz[1/p]_{\ge 0}$, and suppose that $x + t = gh$ for some $g, h \in F[M_0]$ with $g$ a nonunit. Choose $n \in \nn$ clearing all denominators in $\supp g \cup \supp h$, and write $n = p^k m$ with $k \in \nn_0$ and $m \in \nn$ such that $p \nmid m$. Applying the isomorphism $\phi_n$ gives
    \begin{equation} \label{eq:perfect-factor}
        \phi_n(g) \phi_n(h) = y^n + t = (y^m + t_k)^{p^k}.
    \end{equation}
    For every $r \in \zz$, the condition $r/(mp^k) \in \zz[1/p]$ implies that $m \mid r$. Since the valuation $v$ of Lemma~\ref{lem:tower-valuation} satisfies $v(-t_k) = 1/p^k$, Lemma~\ref{lem:valuation-irreducible} shows that $y^m + t_k$ is irreducible in $F[y]$. Unique factorization in $F[y]$ and~\eqref{eq:perfect-factor} therefore give
    \[
        \phi_n(g) = c (y^m + t_k)^e
    \]
    for some $c \in F^\times$ and some $e \in \ldb 1, p^k \rdb$. Because $1/p^k \in M_0$, applying $\phi_n^{-1}$, which sends $y^m$ to $x^{m/n} = x^{1/p^k}$, yields
    \[
        g = c (x^{1/p^k} + t_k)^e = c (x^{1/p^{k+1}} + t_{k+1})^{pe}.
    \]
    The element $x^{1/p^{k+1}} + t_{k+1}$ belongs to $F[M_0]$ and has positive degree. Since $pe \ge 2$, this expresses $g$ as a product of two nonunits. Thus, every nonunit divisor of $x + t$ is reducible, and so $x + t$ has no irreducible divisor. The element $x + t$ is itself a nonzero nonunit, so Remark~\ref{rem:no-atoms} proves that $F[M_0]$ is not atomic.
\end{proof}

\medskip
\subsection{Arbitrary Denominator Towers in Every Characteristic}

For the general construction, take $C$ to be algebraically closed. Let $a \in \nn$, let $\lambda$ be a nonzero element of a field $K$ containing $C$, and let $z$ be an indeterminate over $K$. Then
\[
    z^a - \lambda^a = \prod_{\zeta^a = 1} (z - \zeta \lambda),
\]
where the roots of $z^a - 1$ in $C$ are listed with multiplicity. This convention makes the identity valid even when the characteristic divides $a$.

With this identity in hand, we can prove Theorem~\ref{thm:tower}, which we restate here for the convenience of the reader.

\begin{reptheorem}{thm:tower}
    Let $(d_n)_{n \ge 1}$ be an unbounded sequence of positive integers such that $d_n \mid d_{n+1}$ for every $n \in \nn$, and let $k$ be a field. There exist an extension $F/k$ of transcendence degree one and an element $t \in F$ transcendental over $k$ such that, for every rank-one torsion-free reduced monoid $M_0$ containing $1/d_n$ for every $n \in \nn$, the element $x - t$ has no irreducible divisor in $F[M_0]$. Consequently, for every such monoid $M_0$, the monoid algebra $F[M_0]$ is not atomic.
\end{reptheorem}

\begin{proof}
    Let $C$ be an algebraic closure of $k$, and form $F$ as at the beginning of this section, using the sequence $(d_n)_{n \ge 1}$ of the theorem. Since $C/k$ is algebraic and $F/C(t)$ is algebraic, the extension $F/k$ has transcendence degree one, with $t$ transcendental over $k$. The field $F$ depends only on $k$, the sequence $(d_n)_{n \ge 1}$, the chosen algebraic closures, and the choices of the roots $t_n$ for $n \in \nn$.

    Let $M_0$ be a rank-one torsion-free reduced monoid containing $1/d_n$ for every $n \in \nn$. Then $1 \in M_0$, so $x - t \in F[M_0]$. Suppose that $x - t = gh$ for some $g, h \in F[M_0]$ with $g$ a nonunit. Choose $n \in \nn$ clearing all denominators in $\supp g \cup \supp h$.

    The sequence $(\gcd(n, d_i))_{i \ge 1}$ is increasing under divisibility and consists of divisors of $n$, so it is eventually constant. Choose $i_0, s \in \nn$ such that $\gcd(n, d_i) = s$ for every $i \in \nn_{\ge i_0}$, and set $m := n/s$. Then, with $\Gamma$ as in Lemma~\ref{lem:tower-valuation},
    \begin{equation} \label{eq:group-test}
        \frac{r}{n} \in \Gamma \quad \text{if and only if} \quad m \mid r
    \end{equation}
    for every $r \in \zz$. Indeed, let $r \in \zz$. Since the groups $(1/d_j) \zz$ for $j \in \nn_0$ are nested, the left-hand condition is equivalent to $n \mid d_i r$ for some $i \in \nn_{\ge i_0}$. As $\gcd(n, d_i) = s$ for every such $i$, this is equivalent to $(n/s) \mid r$.

    Fix $i \in \nn_{\ge i_0}$, set $u := t_i^{d_i/s}$, and let $v$ be the valuation of Lemma~\ref{lem:tower-valuation}. Then $u^s = t$ and $v(u) = 1/s$, while $1/s = (d_i/s)(1/d_i) \in M_0$. Applying the isomorphism $\phi_n$ gives
    \begin{equation} \label{eq:tower-factor}
        \phi_n(g) \phi_n(h) = y^n - t = (y^m)^s - u^s = \prod_{\zeta^s = 1} (y^m - \zeta u),
    \end{equation}
    with roots of unity counted with multiplicity. Every $\zeta \in C^\times$ has valuation zero, and so $v(\zeta u) = 1/s$. It follows from~\eqref{eq:group-test} and Lemma~\ref{lem:valuation-irreducible} that every factor $y^m - \zeta u$ in~\eqref{eq:tower-factor} is irreducible over $F$.

    By unique factorization, there are $c \in F^\times$ and $q \in \ldb 1, s \rdb$, as well as $s$th roots of unity $\zeta_1, \ldots, \zeta_q \in C$, with repetitions allowed, such that
    \[
        \phi_n(g) = c \prod_{j = 1}^q (y^m - \zeta_j u).
    \]
    Since $\phi_n^{-1}$ sends $y^m$ to $x^{m/n} = x^{1/s}$ and $1/s \in M_0$, we obtain the following factorization in $F[M_0]$:
    \[
        g = c \prod_{j = 1}^q (x^{1/s} - \zeta_j u).
    \]

    Choose $i' \in \nn_{\ge i}$ with $d_{i'} > s$, and set $a := d_{i'}/s$, so that $a \ge 2$. Since $t_{i'}^{d_{i'}/d_i} = t_i$, we obtain $t_{i'}^a = t_i^{d_i/s} = u$. Choose $\eta \in C^\times$ with $\eta^a = \zeta_1$. Then
    \[
        x^{1/s} - \zeta_1 u = \prod_{\omega^a = 1} (x^{1/d_{i'}} - \omega \eta t_{i'}),
    \]
    where the roots of unity are again counted with multiplicity. Each of these $a$ factors belongs to $F[M_0]$ and has positive degree. After substituting this factorization into the expression for $g$, we see that $g$ is a product of at least two nonunits. Thus, $x - t$ has no irreducible divisor in $F[M_0]$, and Remark~\ref{rem:no-atoms} completes the proof.
\end{proof}

Combining Theorems~\ref{thm:positive} and~\ref{thm:tower}, we obtain the following corollary, which shows that atomicity may be lost and then recovered along a tower of algebraic field extensions.

\begin{corollary} \label{cor:nonmonotone}
    Let $M$ be as in Theorem~\ref{thm:positive}, and let $k$ be a prime field. There exist an element $t$ transcendental over $k$ and an algebraic extension $F/k(t)$ such that $k[M]$, $k(t)[M]$, and $\overline F[M]$ are atomic, whereas $F[M]$ is not atomic, where $\overline F$ is an algebraic closure of $F$.
\end{corollary}

\begin{proof}
    Let $(d_n)_{n \ge 1}$ be the sequence in Theorem~\ref{thm:positive} from which $M$ is built. Since $1/d_n \in M$ for every $n \in \nn$, Theorem~\ref{thm:tower} supplies a field $F$ and an element $t \in F$ transcendental over $k$ such that $F[M]$ is not atomic. In the construction of $F$, the extensions $C/k$ and $F/C(t)$ are algebraic, where $C$ is an algebraic closure of $k$, so $F/k(t)$ is algebraic. Both $k$ and $k(t)$ satisfy the field hypotheses of Theorem~\ref{thm:positive}, and hence $k[M]$ and $k(t)[M]$ are atomic. Let $\overline F$ be an algebraic closure of $F$. The same theorem gives the atomicity of $\overline F[M]$ because $\overline F$ is algebraically closed. Therefore the algebraic tower $k(t) \subseteq F \subseteq \overline F$ has the required properties.
\end{proof}

We close the paper with an example that follows a single element along a tower of fields as in Corollary~\ref{cor:nonmonotone}: the element is irreducible over the first field, has no irreducible divisor over the second, and is a product of three irreducibles over the third.

\begin{example} \label{ex:x-minus-t}
    Let $M$ be the classical Grams monoid, which is the generalized Grams monoid obtained from the sequences $(d_n)_{n \ge 1}$ and $(r_n)_{n \ge 1}$ defined by $d_n := 2^{n-1}$ and $r_n := p_n$ for every $n \in \nn$, where $p_n$ denotes the $n$th odd prime. Let $C$ be an algebraic closure of $\qq$, and let $t$, $(t_n)_{n \ge 0}$, and $F$ be as in the construction at the beginning of this section for the sequence $(d_n)_{n \ge 1}$, so that $t_1 = t$ and $t_{n+1}^2 = t_n$ for every $n \in \nn$. Let $\overline F$ be an algebraic closure of $F$. We consider the element $x - t$ over the three fields of the tower $\qq(t) \subseteq F \subseteq \overline F$.

    First, the element $x - t$ is irreducible in $\qq(t)[M]$. Indeed, for every $n \in \nn$, the polynomial $y^n - t$ is irreducible in $\qq(t)[y]$ by Eisenstein's criterion at the prime $t$ of $\qq[t]$. Hence the polynomial $y - t$ satisfies the hypothesis of Lemma~\ref{lem:substitution} with $c = 1$, and so every factorization of $x - t$ into nonunits of $\qq(t)[M]$ has length $1$.

    Second, the element $x - t$ has no irreducible divisor in $F[M]$: since $1/d_n \in M$ for every $n \in \nn$, this follows from the proof of Theorem~\ref{thm:tower} applied to the field $\qq$, in which the field $F$ and the element $t$ are precisely the ones chosen here. The first steps of the argument are visible in the equalities
    \[
        x - t = \bigl(x^{1/2} - t_2\bigr) \bigl(x^{1/2} + t_2\bigr) \quad \text{and} \quad x^{1/2} - t_2 = \bigl(x^{1/4} - t_3\bigr) \bigl(x^{1/4} + t_3\bigr),
    \]
    which hold in $F[M]$ because $1/2, 1/4 \in M$. Similarly, if $\iota \in C$ satisfies $\iota^2 = -1$ then $x^{1/2} + t_2 = (x^{1/4} - \iota t_3)(x^{1/4} + \iota t_3)$. Each new factor splits again in the same way.

    Third, the element $x - t$ is a product of three irreducibles in $\overline F[M]$. Indeed, let $\tau, \omega \in \overline F$ be such that $\tau^3 = t$ and $\omega^2 + \omega + 1 = 0$. Then
    \[
        x - t = \bigl(x^{1/3} - \tau\bigr) \bigl(x^{1/3} - \omega\tau\bigr) \bigl(x^{1/3} - \omega^2\tau\bigr)
    \]
    in $\overline F[M]$. Each factor on the right-hand side has degree $1/3$, which is the atom $a_1$ of $M$ in the notation of Section~\ref{sec:grams}, and $\nu(a_1) = 0$. Therefore each of the three factors is irreducible by Corollary~\ref{cor:zero-base-degree}. \hfill $\blacksquare$
\end{example}

\bigskip
\section*{Acknowledgments}
\label{sec:acknowledgments}

During the preparation of this paper, the authors were part of PRIMES, a year-long research program in mathematics hosted by the MIT Department of Mathematics. The authors are grateful to the organizers of PRIMES for making possible this rewarding collaboration.

\end{document}